\documentclass[11pt, reqno]{amsart}
\usepackage[T1]{fontenc}
\usepackage{amsfonts}
\usepackage{amsmath}
\usepackage{amsthm}
\usepackage{amssymb}
\usepackage[textwidth=16cm, textheight=22cm, hmarginratio=1:1, vmarginratio=1:1]{geometry}
\usepackage{graphicx}
\usepackage{xcolor}
\usepackage{mathtools}
\usepackage[colorlinks=true, linkcolor=blue]{hyperref}
\usepackage{cleveref}
\usepackage[english]{babel}
\usepackage{lineno}
\usepackage{float}
\usepackage{rustic}
\usepackage{booktabs}
\usepackage{tikz}
\usetikzlibrary{positioning}
\usetikzlibrary{decorations,arrows}
\usetikzlibrary{decorations.markings}

\newtheorem{theorem}{Theorem}[section]

\newtheorem{corollary}[theorem]{Corollary}
\newtheorem{lemma}[theorem]{Lemma}
\newtheorem{conjecture}[theorem]{Conjecture}
\newtheorem{proposition}[theorem]{Proposition}

\numberwithin{equation}{section}
\newtheorem*{claim}{Claim}

\newcommand{\Nzero}{1275}
\allowdisplaybreaks[2]

\emergencystretch=\maxdimen
\title{The Erd\H{o}s-Ne\v{s}et\v{r}il conjecture for graphs of large maximum degree}

\author{Jiawei Cheng}
\author{Runze Wang}
\email{jiawei.cheng.1999@gmail.com}
\email{runze.w@hotmail.com}
\thanks{}


\begin{document}

\sloppy

\begin{abstract}
Let $G$ be a graph, let $\Delta$ denote the maximum degree of $G$, and let $\chi'_s(G)$ denote the strong chromatic index of $G$. Erd\H{o}s and Ne\v{s}et\v{r}il conjectured that $\chi'_s(G)\le\frac54\Delta^2$ if $\Delta$ is even, and $\chi'_s(G)\le\frac54\Delta^2-\frac12\Delta+\frac14$ if $\Delta$ is odd. We prove this conjecture for $\Delta\ge\Nzero$.
\end{abstract}
\maketitle

\section{Introduction}

All graphs in this paper are finite and simple. Let $G$ be a graph. Two distinct edges of $G$ \emph{conflict} if they are incident or if a third edge is incident with both. A \emph{strong edge coloring} of $G$ assigns distinct colors to conflicting edges. Equivalently, each color class is an induced matching. The \emph{strong chromatic index} of $G$, denoted by $\chi'_s(G)$, is the minimum number of colors needed for a strong edge coloring of $G$.

Let $\Delta$ denote the maximum degree of $G$. Erd\H{o}s and Ne\v{s}et\v{r}il proposed the following well-known conjecture~\cite{EN,FSGT}. Both conjectured bounds can be attained by balanced blow-ups of a $5$-cycle.

\begin{conjecture}[Erd\H{o}s and Ne\v{s}et\v{r}il]\label{conj}
Every graph $G$ of maximum degree $\Delta$ satisfies
\[
 \chi'_s(G)\le f(\Delta):=
 \begin{cases}
 \frac54\Delta^2&\text{if $\Delta$ is even},\\[2pt]
 \frac54\Delta^2-\frac12\Delta+\frac14&\text{if $\Delta$ is odd}.
 \end{cases}
\]
\end{conjecture}

A greedy coloring gives $\chi'_s(G)\le2\Delta^2-2\Delta+1$. For sufficiently large $\Delta$, Molloy and Reed~\cite{MR} reduced the coefficient of $\Delta^2$ below $2$. Further improvements followed in~\cite{BPP,BJ,HDK}. Davey, Hurley, de Joannis de Verclos, Kang, and Volec~\cite{DHDKVlocal,DHDKVstrong} introduced local flag algebras and obtained the coefficient $1.73$. Wang~\cite{WangFlag} obtained $1.6388$, and Kang~\cite{Kang} obtained $1.5676$. Using ordered random star forests, Wang~\cite{WangStar} proved $\chi'_s(G)\le1.3332\Delta^2$ for sufficiently large $\Delta$.

In this paper, we prove the sharp bound in Conjecture~\ref{conj} for every $\Delta\ge\Nzero$.

\begin{theorem}\label{thm:main}
Every graph $G$ of maximum degree $\Delta\ge\Nzero$ satisfies
\[
 \chi'_s(G)\le
 \begin{cases}
 \frac54\Delta^2&\text{if $\Delta$ is even},\\[2pt]
 \frac54\Delta^2-\frac12\Delta+\frac14&\text{if $\Delta$ is odd}.
 \end{cases}
\]
\end{theorem}

As a direct corollary, for fractional strong edge colorings, we prove an upper bound of $\frac54\Delta^2$ for every $\Delta$. In a fractional strong edge coloring of $G$, we assign a nonnegative weight to each induced matching so that, for every edge $e$ of $G$, the weights of the matchings containing $e$ sum to at least $1$. The fractional strong chromatic index of $G$, denoted by $\chi'_{s,f}(G)$, is the minimum total weight over all fractional strong edge colorings of $G$.

\begin{corollary}
Every graph $G$ of maximum degree $\Delta$ satisfies $\chi'_{s,f}(G)\le\frac54\Delta^2$.
\end{corollary}
\begin{proof}
If $\Delta=0$, then $\chi'_{s,f}(G)=0$. Assume $\Delta\ge1$ and let $a$ be an even integer such that $a\Delta\ge\Nzero$. Replace each vertex of $G$ by an independent set of size $a$ and each edge $uv$ by all edges between the sets replacing $u$ and $v$. The resulting graph has even maximum degree $a\Delta$ and, by Theorem~\ref{thm:main}, a strong edge coloring with at most $\frac54 a^2\Delta^2$ colors. Two distinct edges of the blow-up conflict whenever they project to the same edge or to two conflicting edges of $G$. Each color class therefore projects to an induced matching. For each induced matching $M$ of $G$, let $c(M)$ be the number of color classes that project to $M$. Give weight $c(M)/a^2$ to $M$. The $a^2$ edges projecting to a fixed edge $e$ have distinct colors, so exactly $a^2$ color classes project to matchings containing $e$. Each of these $a^2$ color classes is counted exactly once in $\sum_{M\ni e}c(M)$. Hence the total weight of the matchings containing $e$ is
\[
 \sum_{M\ni e}\frac{c(M)}{a^2}=\frac{a^2}{a^2}=1.
\]
Since $\sum_M c(M)$ is the number of colors used in the blow-up, the total weight is at most $\frac1{a^2}\cdot\frac54a^2\Delta^2=\frac54\Delta^2$.
\end{proof}

We outline the proof of Theorem~\ref{thm:main}.

Let $X=L(G)^2$ be the graph with vertex set $E(G)$ in which two vertices are adjacent precisely when the corresponding edges conflict. Thus $\chi'_s(G)=\chi(X)$, where $\chi(X)$ is the chromatic number of $X$. A coloring of a set $F\subseteq E(G)$ means a proper vertex coloring of $X[F]$. Conflicts between edges of $F$ are determined in the ambient graph $G$.

A \emph{strong clique} in $G$ is a clique in $X$. The size of a strong clique is a lower bound on $\chi'_s(G)$ because any two edges in a strong clique conflict. Faudree, Schelp, Gy\'arf\'as, and Tuza~\cite{FSGT} studied the maximum size of a strong clique in graphs of maximum degree $\Delta$. Lu, Qiao, Ying, and Song~\cite{LQYS} proved that every strong clique has at most $f(\Delta)$ edges. With the edge weights defined below, our color-exchange argument shows that a counterexample to Theorem~\ref{thm:main} contains a set of edges of large total weight in which almost every pair conflicts. A stability estimate for such sets yields a subgraph close to a balanced blow-up of a $5$-cycle.

For a vertex $x$ of a graph $Y$, let $N_Y(x)$ and $N_Y[x]$ denote its open and closed neighborhoods, respectively, and let $d_Y(x)=|N_Y(x)|$ denote its degree in $Y$. Let $D=\Delta^2$ and define the weights by
\begin{equation}\label{weights}
 q_e=\frac D{5D/2-|N_X[e]|},\qquad q(S)=\sum_{e\in S} q_e
\end{equation}
for $e\in E(G)$ and $S\subseteq E(G)$. For $e=xy$, every edge in $N_X[e]$ is incident with a vertex of $N_G(x)\cup N_G(y)$. Hence $|N_X[e]|\le 2D$ and $q_e\le2$.

Consider a proper partial coloring of $X$ from a palette of $\kappa$ colors. Let $U$ be the set of uncolored vertices, and assume that each vertex in $U$ has a neighbor of every color. For $e\in U$, at least $2\kappa-d_X(e)$ colors occur exactly once among its neighbors. Each color that occurs once gives an exchange that assigns the color to $e$ and uncolors the unique neighbor of $e$ with that color. At the target palette size $\kappa=f(\Delta)$, the lower bound $2f(\Delta)-d_X(e)$ differs from $5D/2-|N_X[e]|=D/q_e$ by at most $\Delta$. Assigning weight $q_e$ to each exchange that colors $e$ gives a total weight of at least $D-2\Delta$ for these exchanges. We compare a lower bound of this form with an upper bound obtained by counting the exchanges in reverse. In a partial coloring with the maximum number of colored edges, the uncolored edges that can receive the color of a fixed colored edge in a reverse exchange form a strong clique.

Suppose that $G$ is a counterexample to Theorem~\ref{thm:main}. It suffices to consider $\Delta$-regular counterexamples, since a strong edge coloring restricts to every subgraph. To obtain a $\Delta$-regular supergraph, at each step take two disjoint copies of the current graph and join the two copies of each vertex of degree less than $\Delta$. Repeat this construction until the largest deficit from degree $\Delta$ reaches zero. Each repetition reduces that deficit by one. Let $G$ be the resulting $\Delta$-regular graph, and let $X=L(G)^2$. Choose an inclusion-minimal set $F\subseteq E(G)$ such that $\chi(X[F])>f(\Delta)$. In Section~\ref{sec:extension}, we use minimality to color the edges of $F$ with both endpoints outside the union of the five parts.

For the rest of the proof fix $n=\Nzero$, so $\Delta\ge n$. All terminating decimals are exact. Let $[P]$ denote the indicator of a statement $P$. The proof has three steps.
\begin{enumerate}
\item In Section~\ref{sec:exchange}, we count color exchanges in both directions. This yields disjoint sets $S,\mathcal B\subseteq F$ whose union is partitioned into induced matchings. Each edge of $S$ conflicts with every edge of $S\cup \mathcal B$ outside its matching.
\item Lemma~\ref{lem:certificate} gives a weighted estimate using rational certificates on at most six positions. In Proposition~\ref{prop:input}, we apply this estimate to $S$ enlarged by a random sample from $\mathcal B$. In Section~\ref{sec:structure}, we find an induced $5$-cycle and use the neighborhoods of its vertices to construct five parts of nearly equal size. Almost all possible edges between consecutive parts are present, and there are few edges within parts or between nonconsecutive parts.
\item In Sections~\ref{sec:extension} and~\ref{sec:integer}, we extend a coloring of the edges outside the five parts. Two nonadjacent vertices in consecutive parts yield pairs of edges that can share a color, with one edge incident with each vertex. We count the colors blocked by the exterior coloring and use the integrality of the part sizes to verify Hall's condition.
\end{enumerate}
For even $\Delta$, consider the blow-up of $C_5$ with all five parts of size $\Delta/2$. Each edge has weight $4/5$ and the entire edge set has weight $D$. For odd $\Delta$, the target is smaller than $5D/4$ by $\Delta/2-1/4$. To obtain the odd-degree bound, we bound the errors in the final step in terms of the missing pairs and degree deficits of the five parts.

\section{Color exchanges}\label{sec:exchange}
Let $Y=X[F]$. In this section neighborhoods and distances are taken in $Y$ unless otherwise indicated. The weights in \eqref{weights} are still computed in $X$. By minimality, $d_Y(e)\ge f(\Delta)$ for every $e\in F$, since otherwise a coloring of $F\setminus\{e\}$ extends to $F$. In particular
\[
 0.799<\frac1{1.25+1/(2\Delta)}\le q_e\le2,\qquad
 D/q_e\le 5D/2-d_Y(e)-1 .
\]
For $S\subseteq F$, let $p=|S|/D$ and $Q=q(S)/D$.

Let $x_+=\max(x,0)$. When $q_e$ is large, counting the two stars at the endpoints of $e$ gives an additional contribution to the stability estimate. In anticipation of that calculation, let
\[
 \psi(q)=1.998(q-1.03)_+^2,\qquad
 Q^*(S)=Q+\frac1{D\Delta}\sum_{e\in S} \psi(q_e).
\]
We retain the original $q_e$ for individual color transfers.

A pair $(S,\mathcal B)$ of disjoint subsets of $F$ is \emph{admissible} if $S\cup \mathcal B$ lies in one open neighborhood of $Y$ and is partitioned into induced matchings of size at most $2\Delta$, with each edge of $S$ conflicting with all edges of the union outside its class.
\begin{proposition}\label{exprop}
There is an admissible pair $(S,\mathcal B)$ satisfying
\[
 Q^*(S)+0.01222\,q(\mathcal B)/D\ge 1-\lambda(p)/n,\qquad
 \lambda(p)=4.2+9.17(1.25-p)_+.
\]
\end{proposition}
Throughout this section suppose the assertion fails.

\subsection{A conditional probability estimate}

Let $t=\lfloor1.2\Delta\rfloor$ and $\kappa=f(\Delta)-t$. A proper partial $\kappa$-coloring of $Y$ is \emph{maximizing} if it colors the maximum possible number of vertices of $Y$. For $W\subseteq V(Y)$, use the uniform distribution on the maximizing partial colorings in which every vertex of $W$ is uncolored, whenever such colorings exist. Call the uncolored vertices outside $W$ free. Let $H_z$ count the free neighbors of $z$.

The $t$ colors kept in reserve suffice as soon as the uncolored vertices induce maximum degree below $t$. To obtain a single coloring satisfying this condition at every vertex, we use a conditioning argument as in the proof of the lopsided Lov\'asz local lemma~\cite{ES}. For $I\subseteq V(Y)$, we will prove by induction on $|I|$ that for every choice of $W$ and $z$,
\begin{equation}\label{eq:ex-goal}
 \Pr(H_z\ge t-1\mid H_b<t\text{ for all }b\in I)
 \le a:=e^{-0.881\Delta}.
\end{equation}
We condition only on events of positive probability. Let $\Omega$ denote the resulting space of colorings. If $I\ne\varnothing$, omitting one member and applying the induction hypothesis gives $\Pr_\Omega(H_z\ge t-1)\le a/(1-a)<2a$ for every $z$.

\subsection{The number of exchanges}
For $e\in V(Y)$, let $\rho_e=\tfrac43(1.25-1/q_e)_+$. Then $0\le\rho_e\le1$. There are $d_Y(e)$ choices for the next vertex after $e$ in a walk in $Y$, and
\[
 \frac{q_e}{D}d_Y(e)\le 2.5q_e-1\le 4^{\rho_e}.
\]
Indeed, the first inequality follows from \eqref{weights}. For the second, let $z=1/q_e$. On $[0.5,1.25]$ the function $\log(2.5-z)-\log z$ is convex and hence bounded above by its chord. For $z>1.25$ we have $2.5q_e-1<1$.

Each walk $x_1,\ldots,x_j$ has a threshold $m_j=s\Delta$, starting at $s=0.065$. At time $v=(j-1)/\Delta$, let
\[
 \beta=3.42+1.02v,\quad A=4.2-0.794\beta-0.782(1.598\beta-10.42)_+,
 \quad K=(10.42-1.598\beta)_+/1.35 .
\]
When appending $y$ to the walk, let
\begin{equation}\label{step}
 m_{j+1}(y)=\min\{2D,m_j+s(A+K\rho_y+1.594s)-0.00002\}.
\end{equation}
Stop at $m_j\ge2D$ for $I=\varnothing$, and at $m_j\ge1.2\Delta$ otherwise. We record the numerical comparison with details so that the check for all integer degrees reduces to one fixed grid.

\begin{claim}
Before stopping the thresholds increase. For $I=\varnothing$ the walk stops by time $3.8$. Otherwise it stops by time $2.9$, with $\sum_{i=2}^j\rho_{x_i}<0.57\Delta$ before the last step.
\end{claim}
\begin{proof}
Use a grid of width $0.001$, numbering the cells from zero. Let $A_i,K_i$ be the values of $A,K$ at the right endpoint of cell $i$. Both sequences are nonincreasing. Interpolate $s$ linearly between successive step times, using the uncapped update on the step that reaches $2D$. Let $z_{-1}=z_0=0.065$ and
\[
 z_{i+1}=z_i+0.001\{z_{i-1}(A_i+1.594z_{i-1})-0.00002\}.
\]
In \texttt{verify.py}, the coefficients $A_i,K_i$, the indicated intermediate products and the increments are rounded down to multiples of $10^{-12}$. The increments are positive up to $100$. Since a step starts at most $1/\Delta<0.001$ before any point of its interval, on cell $i$ its starting value is at least $z_{i-1}$ by induction. The rate is increasing in the starting value on this range. This proves the comparison and monotonicity. The grid sequence reaches $1.2$ by index $2870$ and $100$ by index $3750$. From $100$ onward $A+1.594s-0.00002/s\ge1.56s$ up to time $3.8$. Each uncapped step reduces $1/m_j$ by at least $1.56/(1+2\cdot1.56)/D>0.37/D$, which suffices since $0.05\Delta-2>\Delta/37$, allowing two steps for rounding.

For the second assertion interpolate $\log s$ linearly instead. While the starting value $s<1.2$, the logarithmic rate is at least
\[
 0.997(A+1.594s-0.00002/s+K\rho_y),
\]
by $\log(1+x)\ge x-x^2/2$ and the upper bound $7.5$ on the rate inside the parentheses. Regard $\rho_y$ as a constant control on each step. If its integral reaches $0.57$ at time $v_*$ before stopping, delay this control to the last $0.57$ units, giving it value one there and zero earlier. The cumulative integral against the nonincreasing step function $K_i$ can only decrease at every time, by integration by parts. Delay the start further to the next grid point, say $i/1000$. At least $569$ full cells then remain.

For this delayed lower comparison start the preceding grid again, multiplying each increment by $0.997$ before rounding. From cell $i$ on use instead the increment
\[
 0.000997 z_j(A_j+K_j+1.594z_{j-1}-0.00031)
 \quad\text{in cell }j.
\]
Here $0.00002/0.065<0.00031$. To verify the comparison, integrate the logarithmic rate from zero to any grid point. On each cell $j$ the starting values in the actual walk are at least $z_{j-1}$ by induction and monotonicity. The control contribution dominates its delayed sum over the entire prefix. The remaining rate dominates the grid's uncontrolled logarithmic increment by $\log(1+x)\le x$ and $z_{j-1}\le z_j$. This proves the induction without assuming the actual controls are ordered. For each start through $2900$ the delayed grid sequence reaches $1.2$ within $568$ further cells, a contradiction.
\end{proof}

\subsection{The weights of an exchange}

For a colored vertex $x$, let $P_x$ consist of the vertices $h$ for which $x$ is the only neighbor of $h$ with the color of $x$. A transfer moves this color from $x$ to an uncolored $h\in P_x$. It is reversible. By maximality the uncolored members of $P_x$ form a clique, since two nonadjacent ones could both receive the color. Let $c_x$ count the free members of $P_x$.

At level $j$, restrict $\Omega$ to a family $\mathcal A$ by prescribing $j$ entire color classes with distinct colors and marking a member $x_i$ of the $i$th class for $1\le i\le j$. Let $J$ be the set of colors of these classes and let $x=x_j$. Let $C_y=c_y$ if $y$ has a color outside $J$ and $C_y=0$ otherwise. Before stopping, let
\[
 w_e=q_e/(1-(3.4+j/\Delta)q_e/\Delta),\qquad
 M_y=m_j+s(A+K\rho_y+1.594s).
\]

For $T\subseteq F$, let $w(T)=\sum_{y\in T}w_y$. Let $S_0,\mathcal B$ be the subsets of $P_x$ with $C_y\ge2$ and $C_y=1$, respectively. Let $y\in S_0$ and $z\in S_0\cup \mathcal B$ have different colors. Transfer their colors to distinct free recipients, choosing the recipient of $z$ first. If $y,z$ were nonadjacent, we could now give both the color of $x$ and uncolor $x$, contradicting maximality.

Let $S$ be the union of $S_0$ and the $c_x$ free members of $P_x$. Each such free vertex is adjacent to every vertex of $S_0\cup \mathcal B$. Indeed, if such a vertex $h$ were nonadjacent to $y\in S_0\cup \mathcal B$, a transfer from $y$ to a free recipient would leave $h$ free. We could then assign the color of $x$ to both $h$ and $y$ and uncolor $x$, increasing the number of colored vertices. Thus the color classes on $S_0\cup \mathcal B$, together with the free members of $P_x$ as singletons, give the required partition of $S\cup \mathcal B$. Each class has at most $2\Delta$ edges since it is a matching and each of its edges is incident with a vertex in the union of the neighborhoods of the endpoints of $x$ in $G$.

We claim that
\begin{equation}\label{eq:ex-fine}
 \sum_{y\in S}w_y M_y+w(\mathcal B)\le Dm_j+1.598m_j^2 .
\end{equation}
Since $Q<1-4.2/n$, we have $p<1.25$. Indeed, each edge of $S$ conflicts with all but at most $2\Delta$ edges of $S$, so $p\ge1.25$ would give $Q\ge1.25/(1.25+2/\Delta)>1-4.2/n$. Let $u=1.25-p$. We have
\[
 w_e\le1.012q_e,\quad w_e\le q_e+\beta q_e^2/\Delta,\qquad
 \sum_{S}w_e\rho_e/D\le1.35u .
\]
The first two follow by convexity, checking $v=0,3.8$ and using $q_e\le2$. For the third use $\sum_S q_e\rho_e/D\le (4/3)(1.25Q-p+p/(2\Delta))$, by the minimum weight bound. Here $1.25Q+p/(2\Delta)\le1.25$ and $1.012\cdot4/3<1.35$. For the remaining estimate use the chord of the convex function $\varphi(q)=\beta q^2-\psi(q)$ on $[r,2]$, where $r=0.799$. Let $d=\psi(2)/(2-r)$. Then
\begin{align*}
 \frac1D\sum_{e\in S} \varphi(q_e)
 &\le ((2+r)\beta-d)Q-r(2\beta-d)p\\
 &\le 0.794\beta+(1.598\beta-1.25)u .
\end{align*}
Indeed the second derivative on each side of $1.03$ is positive and the first derivative is continuous. For the last inequality use $Q\le1-4.2/n$, $rd>1.25$ and check the constant term at $v=0,3.8$. The $1.25u$ term in the chord bound combines with the $9.17u$ term in $\lambda(p)$ to give $10.42u$. Let $M_0=m_j+s(A+1.594s)\ge m_j\ge82.875$. Since $1.012\le82.875\cdot0.01222$, the hypothesis implies
\[
 \frac{w(S)+w(\mathcal B)/M_0}{D}
 \le 1-\frac{A+1.35Ku}{\Delta}.
\]
Indeed $w(S)/D\le Q^*(S)+\sum_{e\in S}\varphi(q_e)/(D\Delta)$. For $u\le0.782$ use $n\le\Delta$ and the chord bound. The remaining loss in units of $1/\Delta$ is at least
\[
 4.2-0.794\beta+(10.42-1.598\beta)u\ge A+1.35Ku .
\]
For $u>0.782$, the extra loss from truncating the coefficient at $0.782$ is at most $0.47\cdot1.3/\Delta$, since $(1.598\beta-10.42)_+<1.3$. This is covered by
\[
 Q^*(S)+0.01222q(\mathcal B)/D\le 0.936+2/n+4\cdot0.01222
 <1-(15.6625+0.47\cdot1.3)/n .
\]
Multiplying by $M_0$ and adding $1.35sKu$ gives \eqref{eq:ex-fine}, since $-A(A+1.594s)\le 0.004s\Delta$ when $A<0$ (use $|A|<3$), and the term is nonpositive otherwise.

A transfer can change the number of free recipients of an earlier marked vertex. To account for this, let
\[
 g(0)=0,\quad g(c)=1-c!/82.875^{c-1}\ (1\le c\le5),\quad g(c)=1\ (c\ge6),
\]
and for each free vertex $h$ let
\[
 G(h)=\prod_{i=2}^{j}g(c_{x_i}-[h\in P_{x_i}]).
\]
Let $G_*=\prod_{i=2}^{j}g(c_{x_i})$. For a colored vertex $y$, let $T_y$ be the sum of $G(h)$ over free $h\in P_y$. Then $T_y\le c_yG_*$, with equality at level one. For a transfer from $d$ to $h$ of a color outside $J$, $G(h)$ before the transfer equals $G(d)$ afterwards. Indeed, the prescribed classes are unchanged. The free vertices other than $h$ before the transfer are exactly the free vertices other than $d$ afterward.

\subsection{Counting exchanges in both directions}

Let $B_x$ be the indicator that $I\ne\varnothing$ and that $H_b\ge t-1$ for some $b\in V(Y)$ at distance at most three from $x$. Let
\[
 E(\mathcal A,x)=\left(\sum_{\mathcal A}(T_x-m_jG_*)\right)_+ .
\]
At a stopping node this is at most $2D\sum_{\mathcal A} B_x$. Indeed, $T_x\le H_xG_*$ and $H_x\le2D$. If $I=\varnothing$, then $m_j=2D$. Otherwise $m_j\ge1.2\Delta$, and $H_x>m_j$ implies $B_x=1$ by taking $b=x$.

\begin{claim}
Before stopping we have
\begin{equation}\label{eq:ex-step}
 E(\mathcal A,x)\le6D\sum_{\mathcal A}B_x+
 \sum_{y\in P_x}\frac{w_y}{D}
       \sum_{\mathcal A'\ \mathrm{for}\ y} E(\mathcal A',y),
\end{equation}
where the inner sum is over the subfamilies $\mathcal A'$ of $\mathcal A$ obtained by prescribing the color class of $y$ with color outside $J$ and marking $y$ as $x_{j+1}$.
\end{claim}

\begin{proof}
Give each transfer to a free $h\in P_x$ from a color outside $J$ weight $w_hG(h)$. Before imposing the conditions on $H_b$, there are at least
\[
 2\kappa-d_Y(h)+c_x-1-j\ge D/w_h+c_x
\]
choices, since $h$ has a neighbor of every color and at least $c_x-1$ uncolored neighbors. A violation of a condition on $H_b$ requires $B_x=1$, since the donor is within distance two of $x$. For each coloring with $B_x=1$, the total weight of such transfers is at most $2D\kappa\max_y w_y<6D^2$. In the reverse count, let $y\in P_x$ be the new holder of the color. For an upper bound, sum over all free recipients in $P_y$ without imposing the conditions on $H_b$ after the reverse transfer. The invariance just proved gives
\[
 \sum_{\mathcal A}(D+0.799c_x)T_x
 \le\sum_{\mathcal A}\left(\sum_{y\in S_0\cup \mathcal B} w_y T_y+6D^2B_x\right).
\]
For $y\in S_0$, let $c=c_y$. For the extended prescription defining $\mathcal A'$, we have $G_*'=g(c)G_*$ and $T_y'=g(c-1)T_y$. Hence
\[
 T_y\le M_yG_*+(T_y'-m_{j+1}(y)G_*'),
\]
since $c(1-g(c-1))\le 0.00002+m_{j+1}(y)(1-g(c))$ by $m_{j+1}(y)\ge82.875$ and $720/82.875^4<0.00002$. For $y\in \mathcal B$ simply use $T_y\le G_*$.

By \eqref{eq:ex-fine} the constant terms are at most
\[
 G_*(Dm_j+1.598m_j^2-0.799m_j c_x),
\]
where the subtraction removes the free vertices included in $S$. If $c_y<2$, then $G_*'=T_y'=0$, even when $P_y$ has no free member. Thus summing $T_y'-m_{j+1}(y)G_*'$ over the entire family $\mathcal A'$ gives the same sum as restricting to $c_y\ge2$. This sum is at most $E(\mathcal A',y)$. Finally $m_jc_xG_*\ge m_jT_x$ and $c_xT_x\ge2m_jT_x-m_j^2G_*$, since $(2m_j-c_x)_+c_x\le m_j^2$. Moving the constant terms to the left therefore gives at least $(D+3\cdot0.799m_j)\sum_{\mathcal A}(T_x-m_jG_*)$. Taking positive parts and dividing proves \eqref{eq:ex-step}.
\end{proof}

Fix $x_1$ and sum over choices of its class at level one. Expand \eqref{eq:ex-step} along walks starting at $x_1$. For a fixed walk and coloring all the classes are determined. Thus at a given depth the families for that walk are disjoint, even though walks can overlap.

Compare these walks with simple random walk in $Y$. At depth $k$ the product of the coefficients $w_{x_{i+1}}/D$ divided by the simple random walk probability is at most
\[
 3(1.01)^k \prod_{i=1}^{k}4^{\rho_{x_i}}
 \le 12(1.01)^k4^{0.57\Delta}
\]
when $I\ne\varnothing$. Indeed $w_y\le1.01q_y$ up to time $2.9$, the endpoint weight ratio is at most $3$, and the factor $4^{\rho_{x_1}}$ is at most $4$. For each fixed endpoint $\mathbb E_\Omega B_x\le4(2D)^3a$ by induction and the union bound. Over all depths, the total error after division by $|\Omega|$ is at most
\[
 8000\Delta^9 e^{-0.881\Delta}(1.01)^{2.9\Delta}4^{0.57\Delta}<0.01 .
\]
For the last inequality, use $\log(1.01)\le0.01$. Since $\log(800000\Delta^9)/\Delta$ is decreasing for $\Delta\ge n$, it suffices to check the bound at $\Delta=n$, as in \texttt{verify.py}. For $I=\varnothing$ there are no errors. At level one $G_*=1$ and $T_x=c_x$, so the mean number of transfers from any vertex to free vertices, counted as zero for uncolored vertices, is at most $m_1+0.01$.

\subsection{Finishing the coloring}

\begin{proof}[Proof of Proposition~\ref{exprop}]
For $\operatorname{dist}(z,I)>3$, count transfers to free neighbors of $z$ with no classes specified, using the weights at $j=0$. No condition on $H_b$ can be violated, so $D\mathbb E_\Omega H_z\le 4D(m_1+0.01)/(1-6.8/\Delta)\le0.2615D\Delta$.

Count ordered $r$-tuples of distinct free neighbors of $z$ one vertex at a time. Prescribing the preceding vertices as members of $W$ does not change any $H_b$ for $b\in I$. Hence the expected number of choices for the next vertex is at most $0.2615\Delta$. Dividing by $r!$ converts the ordered-tuple count to a count of $r$-subsets, so $\mathbb E_\Omega\binom{H_z}{r}\le (0.2615\Delta)^r/r!$. Thus $\mathbb E_\Omega(1+s)^{H_z}\le\exp(0.2615s\Delta)$ for $s\ge0$. Taking $1+s=(t-1)/(0.2615\Delta)$ and using $t-1\ge1.1984\Delta$ gives $\Pr_\Omega(H_z\ge t-1)\le e^{-0.885\Delta}$ by Markov's inequality.

For arbitrary $I$, omit its at most $(2D)^4$ members within distance three of $z$. Restoring the omitted conditions one at a time multiplies the bound by at most $(1-a)^{-(2D)^4}$ by induction. Since $\log(4(2\Delta^2)^4)/\Delta$ is decreasing for $\Delta\ge n$, the check at $\Delta=n$ in \texttt{verify.py} gives $4(2D)^4a<1$. Thus $(1-a)^{(2D)^4}\ge1-(2D)^4a>3/4$ and $\Pr_\Omega(H_z\ge t-1)\le 2e^{-0.885\Delta}<a$. This proves \eqref{eq:ex-goal}, including the base case. Taking $W$ empty, we can avoid $H_z\ge t$ at every vertex and greedily finish with $t$ further colors, a contradiction.
\end{proof}

\section{A weighted stability estimate}\label{sec:stability}

Color a nonempty set $S\subseteq F$ red and all other edges blue. Let $p=|S|/D$, $Q=q(S)/D$, and let $\rho D^2$ count unordered nonconflicting pairs in $S$. Let $Z=4\rho/p$. Choose an oriented red edge $ab$ uniformly at random and then choose $c$ uniformly from $N_G(b)$. Let $\nu$ be the probability that $bc$ is blue or that $bc$ is red and $ac$ is an edge.

Let $P$ be the number of ordered induced $5$-cycles $(w_i)$ in $G$ with all five sides red, divided by $2|S|\Delta^3$. For each such cycle let $U_i$ consist of the vertices whose only neighbors on the cycle are $w_{i-1},w_{i+1}$ and whose edges to these two vertices are red. Indices are taken modulo five. These sets are disjoint and $w_i\in U_i$. Let $U=\bigcup_i U_i$ and
\[
 R=\frac{\sum_{(w_i)}|U|}{2|S|\Delta^4}.
\]
Thus $R/P$ is the mean of $|U|/\Delta$ when $P>0$. Since $P=0$ implies $R=0$, the inequality $R>2.415P$ implies that some such cycle satisfies $\sum_i|U_i|>2.415\Delta$.

For a red edge $e=uv$, let $V_e=N_G(u)\cup N_G(v)$ and
\[
 s_e=\frac{|N_G(u)\cap N_G(v)|}{\Delta}+\frac{|E(G[V_e])|}{D}.
\]
Counting incidences on $V_e$ gives $|N_X[e]|=(2-s_e)D$ and $q_e=1/(1/2+s_e)$. Regard $s_e$ as a sum of masses, one per common neighbor and one per edge of $G[V_e]$. Each summand involves at most two vertices besides the endpoints of $e$. Thus the second moment of the weighted sum below can be expressed using patterns on at most six positions, as in Appendix~\ref{sec:certificate}. Give each summand a weight $w$. For the first row of the table in Lemma~\ref{lem:certificate}, use weight one. For the other rows use $0.85$ for common neighbors and for edges incident with one of them. For every other internal edge, each endpoint is adjacent to exactly one of $u,v$. According to how many of these two incidences are blue, use the following weights.
\[
 \begin{array}{c|ccc}
 &0&1&2\\\hline
 \text{blue internal edge}&0.83&1.10&0.89\\
 \text{red internal edge}&0.99&1.16&1
 \end{array}
\]
Let $A_e,C_e$ be the sums with weights $w,w^2$, respectively. The contribution anticipated in Section~\ref{sec:exchange} comes from retaining the squares in the following identity. Let $m_j,w_j$ be the mass and weight of each summand, so that $\sum_jm_j=s_e$. For any $L>0$, expanding gives
\begin{align*}
 (L-A_e)^2+C_e/2-L^2q_e/2
 =(L-A_e-Lq_e/2)^2+\frac12\sum_j m_j(w_j-Lq_e)^2 .
\end{align*}
Fix a row of the table in Lemma~\ref{lem:certificate} whose interval contains $p$. Let $L=B+Kp$ and use the weights for that row. The $2\Delta-1$ edges incident with at least one of $u,v$ all lie in $G[V_e]$. Each has weight at most $1$ in the first row and $1.10$ in the other rows. Indeed, for a star edge with neither end a common neighbor, one of the two incidences is the red root edge and the other has the color of the star edge itself. Thus a red edge of these stars cannot receive weight $1.16$. In each row these bounds give $w_j\le1.03(B+Kl)\le1.03L$ on the two stars. Hence $(w_j-Lq_e)^2\ge L^2(q_e-1.03)_+^2$ for these edges. Their total mass is $(2\Delta-1)/D\ge1.998/\Delta$. Retaining only the corresponding squares and averaging over the red edges gives
\begin{equation}\label{eq:phi}
 \Phi:=\mathbb E[(L-A_e)^2+C_e/2]-\frac{L^2}{2p}
 \ \ge\ \frac{L^2}{2p}(Q^*(S)-1).
\end{equation}
For each row, \eqref{eq:phi} holds for every red set $S\subseteq F$ with $l\le p\le u$, including sets obtained by sampling additional edges.

\begin{lemma}[Computer-assisted estimate]\label{lem:certificate}
For each row with $l\le p\le u$, use the weights for that row and let $L=B+Kp$ and
\[
 \widehat\Phi=\Phi+(u-p)\left(\frac{B^2(p-a)^2}{2pa^2u}+T_0(p-l)\right).
\]
Then
\begin{equation}\label{eq:cert}
 \Phi\le\widehat\Phi\le\epsilon-\mu\nu+cZ-\gamma(u-p)-\xi(2.415P-R).
\end{equation}
\begin{center}
\small
\setlength{\tabcolsep}{3.2pt}
\begin{tabular}{@{}rrrrrrrrrrr@{}}
\toprule
$l$ & $u$ & $a$ & $K$ & $B$ & $T_0$ & $\mu$ & $c$ & $\epsilon$ & $\gamma$ & $\xi$\\
\midrule
$0.49$ & $0.865$ & $0.785$ & $0.24$ & $0.92$ & $0$ & $0.01$ & $6.5$ & $-0.0085840402$ & $0.01$ & $0$\\
$0.865$ & $1.03$ & $0.95$ & $0.545$ & $0.599$ & $0.31$ & $0.008$ & $5.1$ & $-0.0034109793$ & $0.0056$ & $0$\\
$1.03$ & $1.14$ & $1.08$ & $0.545$ & $0.599$ & $0.385$ & $0.008$ & $5.1$ & $-0.002853072$ & $0.0056$ & $0$\\
$1.14$ & $1.2$ & $1.17$ & $0.56$ & $0.55$ & $0.24$ & $0.008$ & $5.1$ & $-0.0025482423$ & $0.0056$ & $0.12$\\
$1.2$ & $1.25$ & $1.22$ & $0.56$ & $0.55$ & $0.21$ & $0.008$ & $5.1$ & $-0.0036$ & $0.006$ & $0.43$\\
\bottomrule
\end{tabular}
\end{center}
\end{lemma}

The nonnegative correction cancels the term in $1/p$, leaving a polynomial of degree at most two in $p$ for fixed moments. Appendix~\ref{sec:certificate} proves the second inequality in \eqref{eq:cert}.

Use mass $\ell=1/\Delta$ per vertex, $1/D$ per edge and product masses on tuples.

\begin{claim}
For any admissible pair $(S,\mathcal B)$ with $S\ne\varnothing$,
\[
 Z\le 2\nu/\Delta+(49+8.01/p)/D .
\]
\end{claim}

\begin{proof}
Restrict the matching classes to $S$. Since two distinct edges in $S$ do not conflict if and only if they belong to the same class, it suffices to bound the mean size of the class containing a uniformly chosen red edge.

First we bound the total excess over $\Delta/2$ of the sizes of classes meeting a fixed vertex $u$. List these classes of positive excess as $C_i$, $1\le i\le m$, with incident edges $uv_i$. We claim
\[
 \sum_i (|C_i|-\Delta/2)\le 2\Delta+2
\]
in ordinary counts. For $m\le1$ this follows from the size bound. For $m\ge2$, let $r_x$ be the number of these matchings with an edge incident with $x$. For $xy\in C_j$ other than $uv_j$, each $v_i$ with $i\ne j$ must be adjacent to $x$ or $y$, since neither endpoint is adjacent to $u$. Choose such an endpoint $z$ and charge $1/r_z$ to $v_i$. For fixed $i$, each neighbor $z$ of $v_i$ is incident with at most $r_z$ edges charged through $z$, since each class is a matching. Thus each neighbor contributes at most $1$, and the total charge to $v_i$ is at most $\Delta$.

Relabel $x,y$ so that $r_x\ge r_y$. Since the matchings are induced, $r_x+r_y\le m+1$ and $v_i$ is nonadjacent to $x$ for the $r_x-1$ indices $i\ne j$ for which $C_i$ meets $x$. Hence the total charge from $xy$ is at least
\[
 \frac{r_x-1}{m+1-r_x}+\frac{m-r_x}{r_x}
 \ge \frac{4m}{m+1}-2 .
\]
Thus $\sum_i(|C_i|-1)\le m(m+1)\Delta/(2(m-1))$.

Consequently $\sum_i(|C_i|-\Delta/2)\le m+m\Delta/(m-1)\le2\Delta+2$ by convexity on $[2,\Delta]$. For a center $xy$ of the neighborhood containing $S$, the set $N_G(x)\cup N_G(y)$ meets every red edge. Summing over at most $2\Delta$ vertices bounds the total excess counted once per red edge by $4.005D$.

Fix a class of $k$ edges $u_iv_i$, $1\le i\le k$. Let $O$ consist of the vertices outside the matching that are joined by a red edge to one of its endpoints. In this proof $|O|$ denotes vertex mass. Let $L_i$ consist of the vertices $z\in O$ with $zu_i\in S$ and $zv_i\notin E(G)$, and define $R_i$ by interchanging $u_i$ and $v_i$. Let $a_i,b_i$ be their respective masses. Let $\alpha_i=1-\ell-(a_i+b_i)/2$ and let $\alpha$ be the mean of the $\alpha_i$. Then $\alpha_i$ is the probability defining $\nu$ conditional on the choice of the unoriented edge $u_iv_i$, since the return step has mass $\ell$ and contributes nothing.

We now show that each class of size $k$ satisfies
\[
 \min(k,\Delta/2)-1\le\alpha\Delta+24.5.
\]
This is immediate for $k\le25$ or $O=\varnothing$. Otherwise every vertex of $O$ is adjacent to an endpoint of each matching edge, since a red edge from this vertex to the matching conflicts with every edge of the class. Thus $O\subseteq V_e$ for every edge $e$ of the class, $|O|\le2$, and the degree within $O$ in vertex mass is at most $1-k\ell$. For any two nonadjacent vertices of $O$, there are at most two indices $i$ for which one vertex belongs to $L_i$ and the other to $R_i$. Indeed, if there were three such indices, the red edge from the first vertex at one index would fail to conflict with the red edges from the second vertex at the other two indices. These two edges are incident and hence cannot both belong to the class of the first edge.

Let $b$ be the mass of edges within $O$. Then $b\le s_e\le0.751$ by minimality. Counting unordered pairs with one vertex in $L_i$ and the other in $R_i$ over all $i$ gives
\[
 k(1-2\ell-2\alpha)\le\sum_i a_i b_i
 \le kb+2(2-b).
\]
Here $a_i b_i\ge a_i+b_i-1$ and the nonadjacent unordered mass is at most $2-b$. Thus $\alpha+\ell\ge 0.1245-1.249/k$. This is at least $k\ell$ for $26\le k\le0.116\Delta$ by concavity and the two endpoints.

For $k>0.116\Delta$, let $t=\min(k\ell,1/2)$ and $h=1-t$. For each $i$, assume $a_i\ge b_i$, interchanging $u_i$ and $v_i$ if necessary. The mass of nonadjacent pairs with one vertex in $L_i$ and the other in $R_i$ is at least $b_i(a_i-h)_+\ge(h/2)(a_i+b_i-2h)_+$. Indeed if $b_i\ge h$ the excess is at most $2(a_i-h)$, and if $b_i<h$ use $b_i(a_i-h)-h(a_i+b_i-2h)=(b_i-h)(a_i-2h)\ge0$. Let $e=t-\ell-\alpha$. Summing the nonadjacent counts gives $khe\le4-2b$. Substituting $(k-2)b\ge k(1-2t+2e)-4$ yields
\[
 e\Delta\le\frac{(2+4t)\Delta}{kh-2h+4}
 \le\frac{2+4t}{t(1-t)}.
\]
The right side is at most $24.5$ on $[0.116,0.5]$, by clearing denominators and checking endpoints. Averaging over edges now proves the claim since $Z=2\mathbb E(k-1)/D$ and $\mathbb E\alpha=\nu$.
\end{proof}

\subsection{Sampling the auxiliary edges}
\begin{proposition}\label{prop:input}
There exist an admissible pair $(S,\mathcal B)$ with $p>1.1344$ and an integer $0\le s\le0.024|\mathcal B|$ such that $\mathbb E(R'-2.415P')>0$ when $\mathcal B'$ is chosen uniformly among the $s$-subsets of $\mathcal B$. Here $P'$ and $R'$ denote $P$ and $R$ for the red set $S\cup \mathcal B'$.
\end{proposition}
\begin{proof}
Take the pair supplied by Proposition~\ref{exprop}. If $p>1.25$, keep $\lfloor1.25D\rfloor$ edges of $S$ and discard $\mathcal B$. The new $Q$ is at least $(1.25-1/D)/(1.25+2/\Delta)>1-4.2/n$ by the original class size bound, so the proposition's exchange inequality is preserved. Also discard $\mathcal B$ whenever $Q\ge1-4.2/n$. Let $b=|\mathcal B|/D$. We have $p>0.46$ and $b<1.54$ since $Q^*(S)\le(2+2/n)p$, $q(\mathcal B)\le4D$ and $p+b\le2$. Moreover, $b\le2(1.25-p)$. For $p<0.5$ use $p+b\le2$ and otherwise, if $\mathcal B$ is retained, use $Q\ge p/(2.5-p-b+2/\Delta)$ and $p(1/Q-1)>2/\Delta$.

Let $\tau=\min(0.024b,0.019)$ and $s=\lfloor\tau D\rfloor$. Choose $\mathcal B'$ as in the statement. Let $z=p+s/D$ be the new red mass and use primes for the statistics of $S\cup \mathcal B'$. As $\tau\ge0.01222b$ and $q_e\ge0.799$, we have
\[
 1-\mathbb E Q^*(S\cup \mathcal B')\le
 H:=\frac{4.2+9.17(1.25-z+\tau)}n-0.799(\tau-0.01222 b)+2/n^2.
\]
Indeed, if $b>0$, then $\mathbb E q(\mathcal B')/D\ge(\tau/b)q(\mathcal B)/D-2/D$ and
\[
 \left(\frac{\tau}{b}-0.01222\right)\frac{q(\mathcal B)}{D}
 \ge 0.799(\tau-0.01222b).
\]
The contribution of $\psi$ on $S$ is unchanged. If $b=0$, then $\tau=0$ and the bound follows directly from Proposition~\ref{exprop}.

Since $H<0.013$ and $1-H\le\mathbb E Q^*(S\cup \mathcal B')\le(2+2/n)z$, we have $z>0.49$. Also, $z\le p+\tau\le1.25$. Recoloring the sampled edges can reduce the contribution of the original red edges to $z\nu'$ by at most $\tau$. Indeed, each orientation of a sampled edge is the second edge of at most $\Delta$ walks of length two whose first edge is oriented and red. Each sampled edge conflicts with all but at most $2\Delta$ edges of $S$. Thus
\[
 z\nu'\ge p\nu-\tau,\qquad
 z Z'\le p Z+8\tau/n+2\tau^2 .
\]
Apply \eqref{eq:phi} and Lemma~\ref{lem:certificate} to $S\cup\mathcal B'$ using any row with $l\le z\le u$, so that $L=B+Kz$ for the coefficients $B,K$ in that row. By the preceding claim and $\nu\le1$, we have $cpZ-\mu p\nu\le c(49p+8.01)/n^2+dp$, where $d=(2c/n-\mu)_+$. Replacing $p$ by $z$ in this upper bound gives
\begin{align*}
 z\xi\,\mathbb E(2.415P'-R')
 &\le z(\epsilon+d-\gamma(u-z))-
 (u-z)\left(\frac{B^2(z-a)^2}{2a^2u}+zT_0(z-l)\right)\\
 &\quad +c\left(\frac{49z+8.01}{n^2}+\frac{8\tau}n+2\tau^2\right)
 +\mu\tau+\frac{(B+Kz)^2}2 H <0 .
\end{align*}
To prove that the upper bound is negative, use $0\le b\le b_*=\min(2-z+0.019,2(1.25-z+0.019))$. For fixed $z$ the bound is convex in $b$ on each of the two ranges defining $\tau$, so it suffices to test $0,\min(b_*,0.019/0.024),b_*$. Split the $z$ interval wherever these formulas change. On each piece the right-hand side is a polynomial of degree at most three. Subdivide each piece into 32 equal subintervals. On every subinterval all four cubic Bernstein coefficients are negative, as verified by rational arithmetic in \texttt{verify.py}. Indeed, if the values at the four equally spaced nodes are $a_0,\ldots,a_3$, the outer coefficients are $a_0,a_3$ and the first inner coefficient is $(-5a_0+18a_1-9a_2+2a_3)/6$. The second inner coefficient is obtained by interchanging $a_0$ with $a_3$ and $a_1$ with $a_2$. The Bernstein basis is nonnegative and sums to one.

The first three rows have $\xi=0$, so the strict inequality forces $z>1.14$ and $\xi>0$. Hence $\mathbb E(R'-2.415P')>0$. The bound $z\le p+0.048(1.25-p)$ gives $p>1.1344$.
\end{proof}

\section{Recovering the five parts}\label{sec:structure}

Let $(S,\mathcal B)$ be the pair given by Proposition~\ref{prop:input}. Color the edges of $S$ red and all other edges of $G$ blue.
\begin{lemma}\label{cycle}
There is an induced cycle $(w_i)_{i\in\mathbb Z/5\mathbb Z}$ with edges in $S\cup \mathcal B$ and disjoint parts $U_i$ of total cardinality greater than $2.415\Delta$. Each $U_i$ contains $w_i$. Each vertex of $U_i$ has exactly two neighbors on the cycle, $w_{i-1}$ and $w_{i+1}$, and both edges belong to $S\cup \mathcal B$. Except possibly in two nonconsecutive parts, both edges belong to $S$ for every vertex of $U_i\setminus\{w_i\}$.
\end{lemma}
\begin{proof}
The denominators in $P'$ and $R'$ are fixed. By Proposition~\ref{prop:input}, summing first over ordered induced $5$-cycles gives a cycle for which, conditional on all its edges belonging to $S\cup \mathcal B'$, the expected total number of vertices in the five parts defined using $S\cup \mathcal B'$ exceeds $2.415\Delta$.

For each $i$, consider the vertices whose only neighbors on the cycle are $w_{i-1},w_{i+1}$ and whose edges to them belong to $S\cup \mathcal B$. Include $w_i$ and all other such vertices with both edges red in $U_i$. Each remaining candidate requires at least one specified edge of $\mathcal B$ outside the cycle to be sampled. Its conditional probability of inclusion is at most $0.024$, since the remaining sampling proportion cannot increase. Each part belongs to two of the five pairs of nonconsecutive parts. Hence some pair contains at least two fifths of the remaining candidates. Include all these candidates in those two parts. Since $2/5>0.024$, the resulting total cardinality is at least the conditional expectation.
\end{proof}

From now on $|\cdot|$ denotes mass, with $\ell=1/\Delta$ per vertex and $1/D$ per edge or unordered pair. Integrals use the same masses.

Fix a cycle as in Lemma~\ref{cycle}. Let $v_i=|U_i|$, $\delta_i=1-v_{i-1}-v_{i+1}$ and $U=\bigcup_iU_i$. For a union $W$ of five parts, let $E_W$ denote the mass of incidences at vertices of $W$ other than those between consecutive parts of $W$.

\begin{lemma}\label{lem:structure}
We have $v_i\ge 0.415$, $\delta_i\ge0$ and $\sum \delta_i\le 0.17$. Missing pairs between any two consecutive $U_i$ form a matching, with total mass $m_0<0.388\ell<0.000305$ over all five positions. Moreover, $E_U<0.08561$.
\end{lemma}

\begin{proof}
For a missing pair $yz$ with $y\in U_i,z\in U_{i+1}$, the edges $yw_{i-1},zw_{i+2}$ do not conflict. Neither vertex lies on the cycle, so at least one of these two edges is red. They belong to the same induced matching, allowing at most one $z$ per $y$ and conversely. Each vertex of $U_i$ therefore has neighbors of total mass at most $\delta_i+2\ell$ outside $U_{i-1}\cup U_{i+1}$. Since $w_i$ is adjacent to every vertex of $U_{i-1}\cup U_{i+1}$, its degree gives $\delta_i\ge0$. Summing and then solving the five equations for $v_i$ gives
\[
 \delta:=\sum \delta_i=5-2|U|\le 0.17,\qquad
 v_i=0.5-\delta/2+\delta_{i-2}+\delta_{i+2}\ge 0.415 .
\]

To bound $m_0$, count blue incidences. Let $r(v)$ be the red degree of $v$ in vertex mass, and let $b(v)=1-r(v)$. We claim that
\[
 \int_U b\le |U|-2p+\delta+\ell|U|\le 0.3162+2.5\ell .
\]
Indeed, let $c(v)$ be the number of neighbors of $v$ on the cycle. Since $c(v)=2$ for $v\in U$, we have $\int_{V(G)\setminus U}c=5-2|U|=\delta$. Every red edge $uv$ with both ends outside $U$ satisfies $c(u)+c(v)\ge2$, since otherwise it would fail to conflict with two cycle edges that conflict with one another. A red edge from $y\in U_i$ to a vertex outside $U$ with no neighbor on the cycle belongs to the matching of $w_{i-2}w_{i+2}$, so there is at most one such edge per $y$. Thus $\int_{V(G)\setminus U}r\le\int_{V(G)\setminus U}cr+\ell|U|\le\delta+\ell|U|$. The claim follows from $\int_{V(G)}r=2p$ and $p>1.1344$.

For the missing $yz$ above, any red $yu$ with $u\in U_{i-1}\setminus N(z)$ belongs to the matching of $zw_{i+2}$. Hence the neighbors in $U_{i-1}$ joined to $y$ by blue edges have total mass at least $v_{i-1}-(\delta_{i+1}+2\ell)-2\ell\ge 0.415-4\ell$. The same applies at $z$. If a vertex belongs to two missing pairs, their other endpoints lie in different adjacent parts, so the blue incidences counted for the two pairs are distinct. There are $m_0/\ell^2$ missing pairs, and each endpoint has mass $\ell$. Thus
\[
 2(0.415-4\ell)m_0/\ell\le\int_U b\le 0.3162+2.5\ell ,
 \qquad m_0<0.388\ell<0.000305 .
\]
This incidence count allows a blue edge to contribute at both ends. Counting unused degree at each of the five parts now gives
\[
 E_U=\sum_i v_i \delta_i+2m_0
 =\delta/2-\delta^2/2+2\sum_i \delta_i \delta_{i+2}+2m_0
 \le\delta/2+2m_0 .
\]
Indeed the cyclic sum of products is at most $\delta^2/4$, since two positive weights not multiplied together can be merged at the one with larger neighbor sum until at most two remain.

Since $\delta\le0.17$ and $m_0<0.000305$, this gives $E_U<0.08561$.
\end{proof}

\section{Extending a coloring across the five parts}\label{sec:extension}
We extend a coloring of the exterior edges of $F$ across a small edge cut, as in Wang~\cite{WangStar}. The cut separates the five parts, after enlargement, from the rest of $G$. We retain the exterior coloring, assign one color to each selected pair of nonconflicting edges, and seek distinct colors for the remaining edges. If Hall's condition fails, some set of uncolored edges between consecutive parts has fewer distinct available colors than it has edges. We use the size and distribution of the cut to bound the number of colors in the remaining palette that are unavailable on every edge of that set. Throughout, conflicts are taken in $G$.

\subsection{Enlarging the parts}

Let $U_0,\ldots,U_4$ be the sets in Lemma~\ref{lem:structure}.

Let $H_i$ consist of the vertices outside $U$ whose nonneighbors in $U_{i-1}\cup U_{i+1}$ have total mass at most $0.046$. These sets are disjoint. Let $A_i=U_i\cup H_i$, $A=\bigcup_i A_i$ and $h=|A\setminus U|$.

Let $O=V(G)\setminus A$ and let $m$ be the mass of missing pairs between consecutive $A_i$. We claim that
\[
 h<0.0908,\qquad m<0.00655,\qquad E_A\le E_U-0.568h,\qquad E_U<0.08561 .
\]
The cut between $U$ and $V(G)\setminus A$ has mass at most $E_U-0.784h$. For $u\in A_i$, the nonneighbors of $u$ in $A_{i-1}\cup A_{i+1}$ have total mass less than $0.1368$, and its neighbors outside this union have total mass at most $\delta_i+0.046$. For $u\in U_i$, the respective bounds on these vertex masses improve to $0.0929$ and $\delta_i+2\ell$.

Membership in two of the sets $H_i$ would require neighbors of total mass at least $3\cdot0.415-0.092>1$. Let $h_i=|H_i|$. The mass of edges from $U_i$ to $H_{i-1}\cup H_{i+1}$ is at most $v_i \delta_i$ plus the mass of missing pairs from $U_i$ to $U_{i-1}\cup U_{i+1}$. Dividing by $v_i$ and summing gives
\[
 2h\le\delta+(2m_0+0.046h)/0.415,\qquad h<0.0908,
\]
since the missing pairs in consecutive parts with one endpoint in $U$ and the other in $A\setminus U$ have total mass at most $0.046h$. Hence $m\le m_0+0.046h+\sum_i h_i h_{i+1} \le m_0+0.046h+h^2/4<0.00655$. Each vertex of $H_i$ has neighbors of total mass at least $1-\delta_i-0.046\ge0.784$ in $U_{i-1}\cup U_{i+1}$. This proves the cut bound. Each addition decreases the mass of exceptional incidences by at least $(2\cdot 0.784-1)\ell$. The individual bounds follow since the additional nonneighbors of a vertex have total mass at most $h$.

The five edges of the cycle lie in $F\cap E(G[A])$. Thus $F\cap E(G[O])$ is a proper subset of $F$. By minimality, fix a coloring of this set from a palette of $f(\Delta)$ colors. Call these edges \emph{precolored}. We shall color all edges meeting $A$.

We retain vertex mass $\ell$ and give edges and colors mass $\ell^2$. Let $f_0=f(\Delta)/D\ge1.25-\ell/2$. Let $C$ be the set of edges between consecutive parts $A_i$ and let $M=|C|$. We call the edges of $C$ \emph{standard}. The exceptional edges are the other edges inside $A$ and the cut edges from $A$ to $O$, of masses $I$ and $B$, respectively. Let $E=E_A=2I+B$. For $u\in A_i$, let $m_u,j_u$ count incident missing pairs and exceptional edges, respectively, in vertex mass. Let
\[
 a_i=|A_i|,\quad a=\min a_i,\quad k_i=1-a_{i-1}-a_{i+1},\quad
 k=\sum k_i,\quad c_i=a_i-1/2,\quad \mathcal Q=\sum c_ic_{i+1}.
\]
Thus $j_u=k_i+m_u$, $k=5-2|A|$, $c_i=k_{i-2}+k_{i+2}-k/2$ and
\begin{equation}\label{eq:ext-count}
 M=1.25-k/2+\mathcal Q-m,\qquad E=k/2-2\mathcal Q+2m .
\end{equation}
Let $p_+,p_-$ be the sums of positive and negative parts of the $k_i$. Then $a p_+\le E$ and $a p_-\le2m$, so for $a'=1/2-(p_++p_-)/2\ge1/2-(E+2m)/(2a)$,
\[
 a_i\ge a',\qquad a_{i\pm2}\ge a'+k_i,\qquad
 \mathcal Q=k^2/4-\sum k_i k_{i+2}\ge-p_+p_-/2\ge-Em/a^2\ge-0.5m .
\]
Indeed $2\mathcal Q=-\sum k_ic_i$. For nonnegative entries of sum $s$ the cyclic product sum is at most $s^2/4$. Merge two entries not multiplied together onto the one with larger neighbor sum until at most two remain, and apply this separately to both signs.

\subsection{Pairing nonconflicting standard edges}

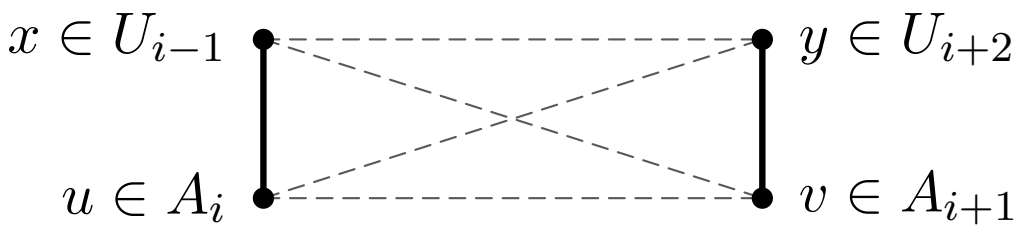
\begin{figure}[ht]
\centering
\begin{tikzpicture}[x=1cm,y=1cm,line cap=round]
\coordinate (x) at (0,1.05); \coordinate (u) at (0,0);
\coordinate (v) at (3.3,0); \coordinate (y) at (3.3,1.05);
\draw[very thick] (x)--(u) (v)--(y);
\draw[densely dashed,black!65] (x)--(v) (x)--(y) (u)--(y) (u)--(v);
\foreach \z in {x,u,v,y} \fill (\z) circle (2pt);
\node[left=3pt] at (x) {$x\in U_{i-1}$};
\node[left=3pt] at (u) {$u\in A_i$};
\node[right=3pt] at (v) {$v\in A_{i+1}$};
\node[right=3pt] at (y) {$y\in U_{i+2}$};
\end{tikzpicture}
\caption{A missing pair $uv$ allows $ux$ and $vy$ to share a color when all four dashed pairs are absent.}
\label{fig:pair}
\end{figure}

A missing pair between consecutive parts allows us to find two standard edges that can receive the same color. We make this choice twice for each missing pair, as illustrated in Figure~\ref{fig:pair}.

\begin{lemma}\label{standard}
There is a family of pairs of nonconflicting standard edges of total pair mass $2m$ such that each standard edge occurs at most once. For a missing pair $u\in A_i,v\in A_{i+1}$, both selected pairs have the form $ux,vy$ with $x\in U_{i-1}$ and $y\in U_{i+2}$.
\end{lemma}

\begin{proof}
For each missing pair $u\in A_i,v\in A_{i+1}$, choose two pairs of unused standard edges $ux,vy$, directed toward $x\in U_{i-1},y\in U_{i+2}$, such that $xv,uy,xy$ are absent. At each vertex $x\in U$, cap the number of incoming edges from each part at $\lfloor(0.29-2m_x)\Delta\rfloor$. Let $W$ be the set of vertices in $U_{i-1}$ at which the cap from $A_i$ is attained, and let $t_W$ be the mass of edges directed from $A_i$ to $W$. Then
\[
 (0.29-\ell)|W|-2\int_W m_x\le t_W\le 2\left(m-\int_W m_x\right).
\]
The lower bound follows from the definition of the cap. For the upper bound, each edge counted by $t_W$ arises from a missing pair between $A_i$ and $A_{i+1}$, and each such pair gives at most two of these edges. None of these pairs is incident with $W$. Since $W$ lies in a single part, $\int_W m_x$ counts each missing pair incident with $W$ exactly once in edge mass. Thus $|W|\le2m/(0.29-\ell)<0.046$. The same bound holds with the direction around the cycle reversed.

First choose $x$. The nonneighbors of $v$ in $U_{i-1}$ have total mass at least $v_{i-1}-\delta_{i+1}-0.046\ge0.369$. In $U_{i-1}$, the nonneighbors of $u$ and the endpoints of edges already selected from $u$ have total mass at most $2m_u$, since these outgoing edges correspond to missing pairs on the other side of $u$. Including the vertices with an edge already directed toward $u$ gives a bound of $0.29$. Indeed, the cap applies if $u\in U$, and otherwise there are no incoming edges and $2m_u<0.274$. The vertices of $U_{i-1}$ at which the cap from $A_i$ is attained have mass less than $0.046$. Thus $x$ can be chosen.

After choosing $x$, exclude the neighbors of $u$ and of $x$ from $U_{i+2}$. The remaining vertices have total mass at least $v_{i+2}-(\delta_i+0.046)-(\delta_{i-1}+2\ell)\ge0.415-0.046-2\ell$. The same bounds of $0.29$ for the exclusions at $v$ and $0.046$ for the vertices at which the cap is attained leave a choice for $y$.

Between any two consecutive parts, the missing pairs and the standard edges used have total mass at most $2m$. Within $U$ these losses have mass at most $2m_0+0.092h$ for one pair of consecutive parts, $4m_0+0.092h$ for any two such pairs and $5m_0+0.092h$ in total. Indeed, each missing pair between $U_i$ and $U_{i+1}$ contributes once there and accounts for two used edges between $U_{i-1}$ and $U_i$ and two between $U_{i+1}$ and $U_{i+2}$. The missing pairs in consecutive parts with one endpoint in $U$ and the other in $A\setminus U$ have total mass at most $0.046h$. Each accounts for at most two used edges within $U$.
\end{proof}

\subsection{Colors used outside the five parts}

For each color $\alpha$ in the palette, let $Z_\alpha$ be the set of vertices of $A$ adjacent to an endpoint of a precolored edge of color $\alpha$. An edge with both endpoints in $A$ can receive $\alpha$ without a conflict with the exterior coloring exactly when both endpoints lie outside $Z_\alpha$.

For $v\in O$ let $W_v=|N(v)\cap A|$. The mass of colors on precolored edges incident with $v$ is at most $\ell(1-W_v)$. Counting their contributions to the sets $Z_\alpha$ gives, for $Y=U,A$,
\begin{equation}\label{outside}
 \sum_\alpha\ell^2 |Z_\alpha\cap Y|
 \le\int_O |N(v)\cap Y|(1-W_v).
\end{equation}

\subsection{Coloring the exceptional edges}

For an exceptional edge $uv$ with $u\in A_i$ and $v\in O\cup A_i$, a \emph{mate} is an unused standard edge between $A_{i-2}$ and $A_{i+2}$ whose endpoints are adjacent to neither $u$ nor $v$.

For $v\in O$, let $s_i=|N(v)\cap U_i|$ and $w=w_v=\sum_i s_i$. Let
\[
 B_0=\int_O w\le 0.08561-0.784h,\quad S_0=\int_O w(1-w),\qquad
 g(w)=0.821w-0.81w^2 .
\]
The integral of $g(w_v)$ over $O$ is $0.011B_0+0.81S_0$. At $v$, at most $(1-w_v)\Delta$ colors occur on precolored edges. We use this bound when verifying Hall's condition.

\begin{lemma}\label{exceptional}
The exterior coloring extends to the pairs from Lemma~\ref{standard} and all exceptional edges, with a distinct color for each pair and each exceptional edge. The colors of some exceptional edges can be reused on distinct mates of total mass $T\ge 0.011 B_0+0.81 S_0$. If $T+\ell^2\le0.005$, the further pairing rule below is exhausted.
\end{lemma}

\begin{proof}
First pair only cut edges from $U$ with mates inside $U$.

Process the vertices of $O$ in nonincreasing order of $w_v$. After processing any prefix $O'$, the cumulative quota for the number of paired cut edges is $\left\lceil\Delta\sum_{v\in O'}g(w_v)\right\rceil$. At each $v$ this requires at most $\lceil\Delta g(w)\rceil\le(g(w)+\ell)\Delta<0.21\Delta$ pairs, and $\lceil\Delta g(w)\rceil\le w\Delta$ since $g(w)\le w$ and $w\Delta$ is an integer. The mass of mates used so far is at most $(0.821-0.81w)B_0+\ell^2$.

Call two indices opposite if they differ by $\pm2$ modulo five. First assume that two opposite indices $i,j$ satisfy $s_i,s_j\ge0.355$, with $j=i+2$. Choose an unused edge with both endpoints outside $N(v)$ before choosing the cut edge. Its endpoints exclude vertices of total mass at most $0.17+4\ell$ in the corresponding part, leaving enough choices since $g(w)+\ell\le g(0.71)+\ell<0.355-0.17-4\ell$.

Let $z=1-s_i-s_j$ and let $l$ be the index between $i$ and $j$. Since $v\notin H_l$, its nonneighbors in $U_i\cup U_j$ have total mass $X=z-\delta_l\in(0.046,0.29]$. For a nonneighbor of $v$ in $U_i$ or $U_j$, consider all nonneighbors of $v$ in $U_{i-1}$ or $U_{j+1}$, respectively, as possible second endpoints. Each of these two target parts has mass at least $0.415+\delta_l$, of which at most $z$ is adjacent to $v$. Thus the candidate vertex pairs have total mass at least $X(0.415-X)$. An unused edge in the first group can serve as a mate for a cut edge to $U_j$, and one in the second group for a cut edge to $U_i$.

After excluding missing pairs and used edges, an unused edge remains since $w\ge1-X-\delta_l$ and
\[
 X(0.415-X)>4m_0+0.092h+\ell^2+
 \begin{cases}
 (0.1406+0.81X)(0.08561-0.784h)& \delta_l\le0.16,\\
 (0.1487+0.81X)(0.075-0.784h)& \delta_l>0.16 .
 \end{cases}
\]
In the second case the formula for $E_U$ gives $E_U<0.075$ using $\sum \delta_i \delta_{i+2}\le\delta(\delta-\delta_l)$.

It suffices to check $X=0.046,0.29$ and $h=0,0.0908$ by concavity in $X$ and affinity in $h$.

If no two opposite indices satisfy $s_i,s_j\ge0.355$, take the cut edges in nonincreasing order of the corresponding $s_i$. For a cut edge to $U_i$, let $b,c$ be the larger and smaller of $s_{i-2},s_{i+2}$, respectively. Then $b\le0.355$. Indeed, if $b>s_i$, all cut edges to the part with neighbor mass $b$ have already been paired, so $b<0.21$. If $b\le s_i$, the bound follows from the exclusion of the first case. Let $D_i=\delta_i+\delta_{i-1}+\delta_{i+1}$. Let $r,s$ be the masses of the common nonneighbors of the endpoints of the cut edge in $U_{i-2}$ and $U_{i+2}$, respectively.

Since $v_{i\pm2}\ge0.415+\delta_i+\delta_{i\mp1}$ and the endpoint in $U_i$ has neighbors of total mass at most $\delta_i+2\ell$ in the union of the two target parts, we have
\[
 \min\{r,s\}\ge \eta:=0.415-b-2\ell>0,\qquad
 r+s\ge0.83-b-c+D_i-2\ell.
\]
Thus $(r-\eta)(s-\eta)\ge0$ gives
\begin{align*}
 rs&\ge\eta(r+s-\eta)\ge (0.415-b-2\ell)(0.415-c+D_i)\\
   &\ge (0.4128-b)(0.415-c+D_i)\ge (0.4128-b)(0.4135-c+0.88h).
\end{align*}
Here $0.415-2\ell>0.4128$. For the last inequality, we use $D_i\ge(1-0.046/0.415)h-2m_0/0.415$. For each added vertex, at least one of its two adjacent core parts belongs to $\{U_{i-1},U_i,U_{i+1}\}$. For any such $U_j$ its total incidences outside its adjacent core parts have mass $v_j \delta_j$ plus the missing incidences there. Divide by $v_j$ and sum over these three parts. The missing pairs involving any added vertex reduce its contribution by at most $0.046/0.415$.

Thus, for $t$ a lower bound for $w$, we need only
\[
 (0.4128-b)(0.4135-c+0.88h)>
 2m_0+0.092h+\ell^2+(0.821-0.81t)(0.08561-0.784h).
\]
Use $m_0\le0.000305$, $\ell\le1/n$ and $h=0,0.0908$. If $b\le0.21$, either $b+c\le0.21$, when $t=0$ suffices, or $s_i\ge c$ since some cut edge to one of the two opposite parts has not yet been paired. Then take $t=b+2c$ and check $b=c=0.21$ by monotonicity. For $0.21\le b\le0.355$ take $t=2b+c$. By affinity in $c$ check $c=0$ and $c=\min\{b,1-2b\}$. These are quadratics or linear forms in $b$. On $c=b$ check also the vertex when it lies in the interval. All differences are positive.

Let $T$ count the exceptional edges paired with standard edges, in edge mass. At present
\begin{equation}\label{eq:ext-quota}
 0.011B_0+0.81 S_0\le T\le 0.821B_0+\ell^2 .
\end{equation}
While $T+\ell^2\le0.005$, pair further cut edges and edges within a part with mates whenever possible, now allowing mates in the enlarged parts $A_{i-2}$ and $A_{i+2}$. For a cut edge $uv$ with $u\in A_i$ and $v\in O$, require that its mate $xy$ satisfy
\begin{equation}\label{eq:ext-eligible}
 j_u+j_x+j_y\le 0.221+W_v,\qquad W_v=|N(v)\cap A| .
\end{equation}
This holds automatically for mates inside $U$, since $0.17+0.046+4\ell<0.221$.

Give all pairs and remaining exceptional edges distinct colors, one per pair or singleton. First color unpaired cut edges from $A\setminus U$, then paired cut edges, then the remaining cut edges. For a cut edge $uv$ and its mate $xy$, exterior conflicts forbid color mass at most $1-W_v+j_u+j_x+j_y$, by counting degrees at exterior neighbors. Omit the mate terms for unpaired cut edges. Thus the total color mass required for the first group, including forbidden colors, is at most $1+0.216+0.216h<f_0$. If no further pairs were formed, exterior conflicts for each initial pair forbid color mass at most $1+0.17+6\ell$. Thus by \eqref{eq:ext-quota} the total color mass required is at most $1+0.17+6\ell+0.216h+0.821B_0+\ell^2<f_0$. If further pairs were formed, the first two groups together have mass at most $0.216h+0.005$, so by \eqref{eq:ext-eligible} the total color mass required is at most $1+0.221+0.216h+0.005<f_0$.

For a remaining cut edge from $U_i$, we use $B\le E_A\le E_U$. If $\delta_i\le0.16$, then $E_U<0.08561$ gives $1+\delta_i+2\ell+B<f_0$. If $\delta_i>0.16$, then by the identity for $E_U$ in the proof of Lemma~\ref{lem:structure} and $\sum_j\delta_j\delta_{j+2}\le\delta(\delta-\delta_i)$, we have $E_U\le\delta/2-\delta^2/2+2\delta(\delta-\delta_i)+2m_0<0.075$. Thus $1+\delta_i+2\ell+B<f_0$ in this case as well. Finally, for all other pairs and singletons the total color mass required, including earlier choices, is at most $4\cdot0.216+2m+I+B<f_0$.
\end{proof}

\subsection{Hall's condition}\label{hall}

Let $C'$ be the set of uncolored standard edges and let $\mathcal P$ be the palette after deleting the colors assigned in Lemma~\ref{exceptional}. In edge and color mass, respectively,
\begin{equation}
 |C'|=M-4m-T,\qquad |\mathcal P|=f_0-2m-I-B.
\end{equation}
The list of available colors for $e\in C'$ is $\{\alpha\in\mathcal P:e\cap Z_\alpha=\varnothing\}$. A system of distinct representatives for these lists would complete a coloring of $F$. As $\chi(X[F])>f(\Delta)$, Hall's theorem gives a nonempty set $R\subseteq C'$ whose lists have a union of color mass less than $|R|$. Let $r=|C'\setminus R|$, let $J=I+B-T$ be the mass of unpaired exceptional edges, and let $L$ be the mass of colors in $\mathcal P$ blocked on all of $R$. Since $|C'|-r>|\mathcal P|-L$, we obtain
\begin{equation}\label{eq:ext-hall}
 f_0<M-2m+J+L-r=1.25-\mathcal Q-m-I-T+L-r,
 \qquad T+r+I+0.5m<L+\ell/2 .
\end{equation}
For each blocked color $\alpha$, $Z_\alpha$ is a vertex cover of the graph with edge set $R$. We first use the cut bound on $U$ to bound $L,m,T$ and then count on $A$ to obtain the bound needed in Section~\ref{sec:integer}.

We use \eqref{outside} for the blocked colors only.

For $Y\in\{U,A\}$, let $P_Y$ be the mass of pairs in consecutive parts of $Y$ that are nonedges or edges outside $R$. Then for each blocked color $\alpha$ we have
\begin{equation}\label{eq:ext-cover}
 |Z_\alpha\cap Y|\ge |Y|-\max_i (y_{i-1}+y_{i+1})-P_Y/\min y_i,
 \qquad y_i=|Y\cap A_i|.
\end{equation}
To see this, let $z_i=|Y\cap A_i\setminus Z_\alpha|$, so $\sum z_i z_{i+1}\le P_Y$. The multilinear expression $\sum z_i-\sum z_i z_{i+1}/\min y_i$ on $0\le z_i\le y_i$ has a maximum at a corner. There, deleting one of two consecutive positive entries cannot decrease it. This proves \eqref{eq:ext-cover}.

Each list has mass greater than $0.6+h$, since $f_0-2m-I-B-2\cdot0.216>0.6+h$. The edges meeting $A\setminus U$ have mass at most $h$, so the edges of $R$ inside $U$ have mass greater than $0.6$. Each blocked color covers these edges through $Z_\alpha\cap U$, and each vertex covers edge mass at most $\ell$. Thus $|Z_\alpha\cap U|>0.6$ for every blocked color, giving $0.6 L\le S_0$ and $L<0.143$ by~\eqref{outside}. Now $P_U\le5m_0+0.092h+T+r$, so
\[
 S_0\ge L F(L,h),\qquad
 F(L,h)=1.415-(0.001525+0.092h+L+\ell/2)/0.415.
\]
At $h=0.0908$ the function $F$ exceeds one for $L\le0.143$, and $L F(L,0.0908)>0.08561$ throughout $[0.074,0.143]$ by concavity. Thus $L<0.074$ and $h\le(0.08561-L)/0.784$ since $B_0\ge S_0\ge L$. By \eqref{eq:ext-quota} and \eqref{eq:ext-hall},
\[
 0.821 L F(L,(0.08561-L)/0.784)\le 0.821 S_0<L+\ell/2.
\]
This excludes $[0.0042,0.074]$, again by checking endpoints. Substitution now gives
\begin{equation}\label{eq:ext-small}
 L<0.0042,\quad L\le0.725S_0,\quad m<\ell,\quad
 T<0.00473,\quad 2m+T<0.0064 .
\end{equation}
Here $m<\ell$ follows since $T\ge0.821 S_0$ and $L\le0.725S_0$. Then $2m+T<L+\ell/2+1.5m<0.0042+2\ell$. Since $T+\ell^2<0.005$, the pairing is maximal under the rule in Lemma~\ref{exceptional}. Between two consecutive parts, missing pairs and used edges have total mass at most $2m+T$. Thus a cut edge or an edge within a part must have been paired if its candidate vertex pairs have mass greater than $2m+T$ and every unused edge among them is eligible.

\subsection{Counting blocked colors and ineligible edges together}

Fix $v\in O$ and first consider its cut edges to $U$. If two opposite $s_i,s_j$ are at least $0.355$, the two pairs of target parts in the proof of Lemma~\ref{exceptional} contain candidate vertex pairs of total mass at least $X(0.415-X)>4m+T$. Hence an unused edge avoiding $N(v)$ remains. Every cut edge to the corresponding part whose endpoint in $U$ is adjacent to neither endpoint of this unused edge must already have been paired. The paired cut degree at $v$ is therefore at least $0.355-0.17-4\ell>0.18$ in vertex mass.

Otherwise, if the largest $s_i$ is at least $1/3$, every cut edge to that part has been paired. Indeed, with $b,c$ as above, the product is at least $(0.4128-b)(0.415-c)>0.0064$, by $c\le\min\{b,1-2b\}$ and checking $b=1/3,0.355$. If the largest $s_i$ is below $1/3$, the same conclusion holds for every cut edge from $v$ to $U$. In particular the paired cut degree at $v$ is at least $\min\{w,0.18\}$ in vertex mass.

For $w\le0.70$ the initial quota satisfies $g(w)\ge0.725w(1-w)+0.036w$. For $w>0.70$ the paired cut degree is at least $0.18>0.725w(1-w)+0.036w+\ell$, since the right side is decreasing on this range. The vertices with $w>0.70$ are processed first. If there is at least one such vertex, its surplus of at least $\ell$ in vertex mass gives at least $\ell^2$ in edge mass, covering the possible rounding loss of at most $\ell^2$ on the remaining vertices. If there is no such vertex, the cumulative quota is rounded up and there is no loss. Hence $T\ge0.725S_0+0.036B_0$. Consequently
\[
 I+0.5m+0.036B_0<\ell/2,\qquad
 E\le(1+h/0.415)(B_0+2I)+2m<17\ell.
\]
To bound $E$, recall that $j_u=k_i+m_u$ for $u\in A_i$. Thus $v_i(k_i)_+\le\int_{U_i}j_u$ and
\[
 \int_{A\setminus U} j_u
 \le \sum_i h_i(k_i)_++\int_{A\setminus U}m_u
 \le \frac{h}{0.415}\int_U j_u+2m.
\]
Since $\int_U j_u\le B_0+2I$ and $E=\int_A j_u$, this gives the first inequality for $E$. The second follows from $(1+h/0.415)/0.036<34$ and $I+0.5m+0.036B_0<\ell/2$. Now $a\ge a'>0.475$ and $\mathcal Q\ge-0.08m$. By \eqref{eq:ext-cover} each blocked color satisfies
\[
 |Z_\alpha|\ge1.5-(E/2+m+P_A)/a,\qquad
 P_A=5m+T+r<4.5m+0.00473 .
\]
Here $k_i\ge-m/a_i$ since the missing pairs incident with $A_i$ have mass at most $m$. Thus $|Z_\alpha|>1/0.69$, giving $L\le0.69\int_O W_v(1-W_v)$.

\begin{lemma}\label{joint}
Every cut edge at $v\in O$ with $W_v<0.35$ has been paired, and $J+L\le I+0.80B$. If in addition $a,a'\ge0.498$, $E\le1.8\ell$ and $m\le0.149\ell$, the paired cut degree at each $v$ with $W_v\ge0.35$ is at least $\min\{W_v-0.007,0.39\}$.
\end{lemma}

\begin{proof}
Let $uv$ be a cut edge with $u\in A_j$ and $v\in O$. If $W_v<0.35$, then $uv$ has been paired, since the product of the common nonneighbor masses in $U_{j-2}$ and $U_{j+2}$ is at least $(0.415-0.046-0.35)\cdot 0.415>0.0064$. Indeed, both $U_{j-2}$ and $U_{j+2}$ have mass at least $0.415+\delta_j$, and the endpoint in $A_j$ has neighbors of total mass at most $\delta_j+0.046$ in their union. The two common nonneighbor masses are therefore each at least $0.415-0.046-0.35$ and have sum at least $2\cdot0.415-0.046-0.35$. The product bound follows as in the proof of Lemma~\ref{exceptional}.

Now assume $W_v\ge0.35$. Every mate satisfies \eqref{eq:ext-eligible}, since $E/a+3\cdot0.1368<0.221+0.35$. We give the following bounds for two ranges, using the second later. The table gives lower bounds $a_*$ for $a,a'$ and upper bounds $E_0,m_*,T_0$ for $E,m,T$.
\[
 \begin{array}{c|cccc|ccc}
 & a_* &E_0&m_*& T_0 & s_* & \theta & \text{paired at }v\\\hline
 1 & 0.475 & 17\ell & \ell & 0.00473 & 0.34 & 0.10 &\ge 0.30\\
 2 & 0.498 & 1.8\ell & 0.149\ell & 1.8\ell & 0.40 & 0.01 &
       \ge\min\{W_v-0.007,0.39\}
 \end{array}
\]
To prove the last column, let $s_j=|N(v)\cap A_j|$ for each $j$ and choose $i$ maximizing $s_i$. Let $b,c$ be the larger and smaller of $s_{i-2},s_{i+2}$, respectively. For a cut edge $uv$ with $u\in A_j$, we use $a_{j\pm2}\ge a_*+\max\{k_j,0\}$ and $j_u=k_j+m_u$.

If $s_i<s_*$, then for every $j$ and every cut edge $uv$ with $u\in A_j$ and $m_u\le0.05$, the product of the common nonneighbor masses in $A_{j-2}$ and $A_{j+2}$ is at least $(a_*-s_*-0.05)(a_*-s_*)>2m+T$. Hence every such edge has been paired. If $s_i\ge s_*$ but $b\le0.40$, the same holds for such edges to $A_i$, since $(a_*-b-0.05)(a_*-c)>2m+T$ by checking $b=1/3,0.40$ as above. The vertices with $m_u>0.05$ have mass at most $2m/0.05$ overall and $m/0.05$ in a single part, giving the stated bounds in these two cases.

If $b>0.40$, let $j$ be an index opposite $i$ with $s_j=b$. Then $s_i,s_j>0.40$. Let $l$ be the index between $i$ and $j$ and let $X=1-s_i-s_j-k_l$. Then $0.046\le X\le0.20+m/a_*<0.203$. As in the proof of Lemma~\ref{exceptional}, the first endpoints in $A_i\cup A_j$ have mass $X$. Each target part for the second endpoint has mass at least $a_*+k_l$, of which at most $1-s_i-s_j=X+k_l$ is adjacent to $v$. Thus the candidate vertex pairs have mass at least $X(a_*-X)$. After excluding missing pairs and used edges, the unused edges avoiding $N(v)$ have mass at least $X(a_*-X)-4m-T$. Over these edges $xy$ the mean of $j_x+j_y$ is at most
\[
 \frac E{a_*}+\frac{(1-a_*+2X)m}{X(a_*-X)-4m-T}<\theta .
\]
Indeed the first endpoints in $A_i\cup A_j$ have missing incidences of mass at most $m$, each repeated with weight at most $1-a_*$ by $a_i\le1-a'$ from the identity for $c_i$. The other endpoints have at most $2m$, repeated with weight at most $X$. For the inequality clear the positive denominator and check $X=0.046,0.203$ by concavity. For some such edge $xy$, the neighbors of $x$ or $y$ in the corresponding part have mass at most $\theta$. Hence the paired cut degree at $v$ is at least $0.40-\theta$. This proves the table.

For the first application, every cut edge at a vertex with $W_v<0.35$ has been paired, and $0.69W_v(1-W_v)\le0.80W_v$. At all other vertices the unpaired cut degree plus $0.69W_v(1-W_v)$ is at most $W_v-0.30+0.69W_v(1-W_v)<0.80W_v$ by row 1, since $0.89W_v-0.69W_v^2<0.30$. Integrating gives $J+L\le I+0.80B$.
\end{proof}

\section{The integer degree count}\label{sec:integer}
For each $i$, the sum $a_{i-1}+a_{i+1}$ is the number of possible standard neighbors of a vertex in $A_i$, in vertex mass.

The deficits $k_i$ may be negative. We first use parity and the degree sum to reduce the proof to $k\in\{\ell,3\ell\}$ with $\Delta$ odd.

\subsection{Bounding the total deficit}

Since $|A|/\ell$ is the ordinary cardinality of $A$, we have
\[
 \frac{k}{\ell}=5\Delta-2\frac{|A|}{\ell}\equiv\Delta\pmod 2.
\]
For even $\Delta$ we have $f_0=1.25$. For odd $\Delta$ we have $1.25-f_0=\ell/2-\ell^2/4$.

Substituting the bound on $J+L$ from Lemma~\ref{joint} into \eqref{eq:ext-hall} and using \eqref{eq:ext-count} and $\mathcal Q\ge-0.08m$ gives
\[
 f_0<1.25-0.10k-1.35m-0.60I-r .
\]

If $k<0$, then $m\ge 0.475\max\{\ell,|k|/2\}$, since a single negative $k_i$ forces missing pairs of total mass at least $0.475\ell$ and $2m\ge a p_-\ge0.475|k|$. Let $q=-k/\ell\ge1$. Then $1.25-f_0$ is greater than $\ell(1.35\cdot 0.475\max\{1,q/2\}-0.10q)$. This lower bound is positive for every $q$ and exceeds $\ell/2$ for $q=1$ and $q\ge3$. Since $q$ has the parity of $\Delta$, this excludes negative $k$. When $k\ge0$, the strict inequality above excludes even $\Delta$ and gives $k<5\ell$. Thus $\Delta$ is odd and $k=\ell$ or $3\ell$. In particular $m<0.297\ell$ and every $k_i$ is nonnegative.

\subsection{One unit of deficit}
If $k=\ell$, rotate the indices so that $k_0=\ell$. Then $\mathcal Q=\ell^2/4$ and $M=f_0-m$. Outside $A_0$ the exceptional incidences have mass at most $2m$ in total and at most $m$ in each part.

Let $uv$ be a cut edge with $u\in A_0$ and $v\in O$. If $W_v<0.35$, then $uv$ has been paired by Lemma~\ref{joint}. Assume $W_v\ge0.35$. Each of $A_{-2},A_2$ has mass at least $1/2-\ell/2>0.499$. In each of these parts the neighbors of $v$ have mass at most $m/\ell<0.297$ by the incidence bound above. Since $j_u=\ell+m_u<0.138$, the common nonneighbors of $u,v$ in each part have mass at least $0.499-0.138-0.297$. The product of the two masses exceeds $2m+T$, since
\[
 2m+T\le2m+E=\ell/2-\ell^2/2+4m<1.69\ell<(0.499-0.138-0.297)^2.
\]
Every mate satisfies \eqref{eq:ext-eligible} by the proof of Lemma~\ref{joint}, so maximality implies that $uv$ has been paired.

For every $x\in A_i$, we have $j_x=k_i+m_x\le\ell+m_x<0.138$. All edges within parts have also been paired since $(0.475-2\cdot0.138)^2>1.69\ell$. Hence $J\le2m$. For every color $\alpha$ we have $|Z_\alpha|\le a_0+2m/\ell<1/0.69$, so $L=0$. Substituting $M=f_0-m$, $J\le2m$ and $L=0$ into \eqref{eq:ext-hall} gives $f_0<f_0-m-r\le f_0$, a contradiction.

\subsection{Three units of deficit}
For $k=3\ell$ we have $m<0.149\ell$, $\mathcal Q\ge0$, $T\le E<1.8\ell$ and $a,a'>0.498$. Applying \eqref{eq:ext-cover} with $P_A<4.5m+0.00473$ gives $|Z_\alpha|>1/0.676$ for each blocked color $\alpha$. Hence $L\le0.676\int_O W_v(1-W_v)$ by \eqref{outside}. Let $N$ be the mass of the vertices $v\in O$ with $W_v\ge0.35$. By Lemma~\ref{joint}, the unpaired cut degree is zero when $W_v<0.35$, and for $W_v\ge0.35$ it is at most $\max\{0.007,W_v-0.39\}\le0.676W_v^2-0.02$. Integrating and using \eqref{eq:ext-hall} and \eqref{eq:ext-count} gives
\[
 J+L\le I+0.676B-0.02N,\qquad
 f_0<1.25-0.162k-1.64m-0.352I-0.02N-r.
\]
Since $N$ is a multiple of $\ell$ and $0.5-3\cdot0.162=0.014<0.02$, we have $N=0$, $m<0.009\ell$, $J\le I<0.04\ell$ and $r<0.014\ell$. Since $k_i\ge0$ for every $i$, we have $\mathcal Q=k^2/4-\sum_i k_i k_{i+2}\le9\ell^2/4$. Thus \eqref{eq:ext-count} gives $M-f_0\le-\ell+2\ell^2-m$. Together with $J<0.04\ell$, this implies $L>0$ by \eqref{eq:ext-hall}.

We have $|C\setminus R|\le4m+E+r<1.57\ell$. In each part the vertices with $m_u=0$ have total mass greater than $0.47$, since those with $m_u>0$ have mass at most $2m/\ell<0.018$. For any two consecutive parts, every pair between their respective sets of vertices with $m_u=0$ is a standard edge. These edges have total mass greater than $0.47^2>1.57\ell$, so at least one of them belongs to $R$.

If two consecutive parts had zero deficit, the vertices with $m_u=0$ in these parts would be incident with no exceptional edges and hence would lie outside every $Z_\alpha$. Since $L>0$, no edge between these two sets of vertices could belong to $R$, a contradiction. Thus the indices $i$ with $k_i>0$ form a vertex cover of the cycle on the part indices. Since $\sum_i k_i=3\ell$, up to rotation we have $(k_i)/\ell=(1,1,0,1,0)$.

Now $\mathcal Q=\ell^2/4$ and \eqref{eq:ext-hall} gives $L>\ell+3m-J+r$. Applying the observation about consecutive parts to $A_1,A_2$, choose an edge $xy\in R$ with $x\in A_1$, $y\in A_2$ and $m_x=m_y=0$. As $j_y=0$ and $j_x=\ell$, the vertex $y$ has no neighbor in $O$ and $x$ has at most one. Since $L>0$, $x$ has exactly one neighbor $v$ in $O$. Every blocked color occurs on a precolored edge incident with $v$. The cut edge at $v$ leaves at most $\Delta-1$ such edges, so $L\le(\Delta-1)\ell^2=\ell-\ell^2$. Hence $J>3m+r+\ell^2$. Since $J,m,r$ are multiples of $\ell^2$, we obtain $J\ge3m+r+2\ell^2$.

All unpaired exceptional edges are internal. Vertices with $m_u>0$ account for exceptional incidences of mass at most $4m$ since $j_u\le2m_u$ there. Thus at least $(2J-4m)/\ell^2\ge4$ distinct vertices with $m_u=0$ are incident with exactly one exceptional edge, whose other endpoint also lies in $A$. Each such vertex lies in a part of positive deficit adjacent to a part of zero deficit. Its edges to vertices with zero missing count in that adjacent part have mass greater than $0.47\ell$. These edge sets are disjoint since each edge has just one endpoint in a part of positive deficit. Both endpoints lie outside every $Z_\alpha$, so all these edges lie outside $R$. This contradicts $|C\setminus R|<1.57\ell$ since $4\cdot0.47\ell>1.57\ell$.

\begin{proof}[Proof of Theorem~\ref{thm:main}]
Proposition~\ref{exprop}, Proposition~\ref{prop:input} and Lemma~\ref{lem:structure} give the five parts in the assumed counterexample. The preceding count proves Hall's condition for the lists defined in Section~\ref{hall}. Thus the exterior coloring extends to $F$, contrary to $\chi(X[F])>f(\Delta)$.
\end{proof}

\section*{Declaration of generative AI use}
OpenAI's GPT-6.3 Astra was used to assist with proof development and text editing. The authors have independently reviewed, verified, and edited all AI-generated content and take full responsibility for the final manuscript.

\appendix
\section{The computer-assisted estimate}\label{sec:certificate}
We prove Lemma~\ref{lem:certificate} using local flag algebras~\cite{DHDKVlocal,DHDKVstrong}. Following~\cite{LQYS}, we distinguish the edges of $S$ from the remaining edges of $G$. Our calculation bounds a weighted sum over $S$, with an explicit error term for nonconflicting pairs in $S$. Throughout this appendix $G$ is $\Delta$-regular, $S$ is the set of red edges, $m_S=|S|$, $D=\Delta^2$ and $p=m_S/D$. All sizes here are ordinary cardinalities.

\subsection{From reciprocal weights to two moments}

The lower bound \eqref{eq:phi} reduces the problem to bounding $\widehat\Phi$. The correction in \eqref{eq:cert} cancels the reciprocal of $p$. This allows us to express the objective using only counts on at most six positions. We retain every pattern on at most six positions whose underlying graph has a red edge in each component, including the pattern of two nonconflicting red edges. Thus the counting identities remain exact even when $S$ is not a strong clique.

\subsection{Patterns and normalization}

Assign color $2$ to a red edge, $1$ to a blue edge and $0$ to a nonedge or a pair of identical vertices. A pattern on positions $0,\ldots,v-1$ specifies a color for each pair of distinct positions. Its underlying graph has precisely the pairs colored $1$ or $2$ as edges. Encode the pattern by listing the colors in lexicographic order of the pairs $ij$ with $i<j$. For example, $201$ records a red edge $01$, a nonedge $02$ and a blue edge $12$.

For $2\le v\le6$, keep the patterns $H$ with a red edge in every component. For each such $H$, let
\[
 X_H=\frac{\bigl|\{\varphi:\{0,\ldots,v-1\}\to V(G)\mid
              \varphi\text{ preserves all pair colors of }H\}\bigr|}
                  {2m_S\Delta^{v-2}} .
\]
For the pattern $\mathbf e$ consisting of a single red edge, $X_{\mathbf e}=1$. Starting with $\mathbf e$, append either a position joined to at least one existing position or a separate red edge. Index all relabelings of the first representative encountered. To see that this gives all the required patterns, consider a pattern other than $\mathbf e$. If a component has at least three positions, choose a spanning tree of that component containing a fixed red edge and delete a leaf other than the endpoints of this edge. If every component is a single red edge, delete one component. In either case each remaining component still contains a red edge. Listing digits in lexicographic pair order gives
\begin{gather*}
 \nu=X_{201}+X_{211}+2X_{221}+X_{222},\\
 Z=X_{200002},\qquad P=X_{2002200202},\qquad R=5X_H .
\end{gather*}
Here $X_{212}=X_{221}$ and each nonconflicting pair gives eight maps, so $X_{200002}=8\rho D^2/(2m_S D)=Z$. The cycle has distinct adjacency rows, forcing injectivity.

\begin{figure}[ht]
\centering
\begin{tikzpicture}[x=1cm,y=1cm,baseline=(current bounding box.center)]
\coordinate (a) at (0,0.43);
\coordinate (b) at (1.33,0);
\coordinate (c) at (0.81,-0.92);
\coordinate (d) at (-0.81,-0.92);
\coordinate (e) at (-1.33,0);
\coordinate (f) at (0,1.22);
\draw[very thick,red!50!black] (a)--(b)--(c)--(d)--(e)--cycle;
\draw[very thick,dashed,red!50!black] (b)--(f)--(e);
\foreach \z in {a,b,c,d,e,f} \fill (\z) circle (2pt);
\node[below] at (a) {$0$};
\node[right] at (b) {$1$};
\node[right] at (c) {$2$};
\node[left] at (d) {$3$};
\node[left] at (e) {$4$};
\node[above] at (f) {$5$};
\end{tikzpicture}
\caption{The pattern $H$. The dashed edges are the two new red edges.}
\label{fig:pattern}
\end{figure}
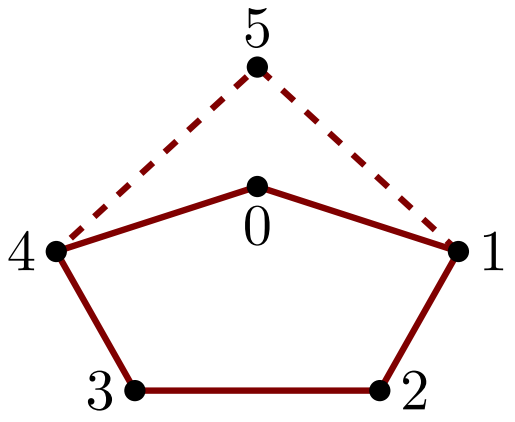

To obtain the pattern $H$ in Figure~\ref{fig:pattern}, add position $5$ to the red cycle. For $1\le i\le4$, give the pair $i5$ the same color as $0i$, and give $05$ color $0$. For each labeled cycle the choices at $5$ are precisely the vertices of $U_0$, including the image of $0$ itself. Rotating the labels accounts for the factor five in $R=5X_H$.

\subsection{Linear relations}

For $v\le5$ let $A_{H,i}$ be the sum over extensions by a neighbor of position $i$, minus $X_H$. It vanishes by regularity. For $v\le4$ let $\mathcal T X_H$ be half the sum over extensions by an ordered red edge, possibly a new component. The $2m_S$ choices give $\mathcal T X_H=pX_H$. Both sums count every labeled extension.

\subsection{Products with common roots}

Fix $r\ge1$ labeled roots with prescribed digits and add $j\ge1$ positions, $r+2j\le6$. Use connected flags containing a red edge in which all red edges pairwise conflict. Group flags by permutations of the added positions. For a root map $\psi$ let $v_i(\psi)$ count extensions to all labeled flags of group $i$. Then
\[
 W=\frac{\sum_\psi v(\psi)v(\psi)^{\mathsf T}}{2m_S\Delta^{r+2j-2}}
 \quad\text{is positive semidefinite.}
\]
To expand $W_{ik}$ identify the roots in a representative pair and sum over all digits across the two sets of new positions. Multiply by both group sizes. All resulting patterns are kept. Independent extensions give the exact product since images may overlap.

\subsection{Representing the objective}

For an oriented red edge $e=uv$, let $z,w$ range independently over the vertices of $G$, with repetitions allowed. Let $I(z)=[z\in V_{uv}]$, $J(z)=[z\in N_G(u)\cap N_G(v)]$ and
\[
 g=[zw\in E(G)]I(z)I(w)+J(z)[w\in N_G(u)]+J(w)[z\in N_G(u)] .
\]
The sum of $g$ over all ordered pairs $(z,w)$ is $2Ds_{uv}$. Give $g$ the weight $\omega$ from Section~\ref{sec:stability}. If either $z$ or $w$ is a common neighbor of $u$ and $v$, all nonzero terms of $g$ receive the same weight. Thus $g\omega,g\omega^2$ sum to $2DA_e,2DC_e$. They are symmetric in the added positions. Let $M_1=\mathbb E A_e$, $M_2=\mathbb E A_e^2$ and $M_c=\mathbb E C_e$. Then $4M_2$ is the rooted product of $g\omega$ with itself. Every pattern with $g>0$ is an admissible flag for this rooted product. Indeed, each new position is adjacent to a root. If $zw$ is red, it conflicts with $uv$, and in either other pairing of disjoint red edges the roots are joined by $uv$.

For $2M_1$ first count twice the common neighbors on three positions and internal edges on four ordered positions, always with $uv$ red. Add the four-position correction $g(\omega-1)$. Use $g(\omega^2-1)$ instead for $2M_c$.

\subsection{Rational certificates}

Let $A$ be the column of the neighbor-extension forms and $X_{\le4}$ the column of the 54 variables of order at most four. In the ordered list
\[
 4M_2,\quad 2M_1,\quad X_{\mathbf e},\quad
 2\mathcal T X_{\mathbf e},\quad 4\mathcal T^2 X_{\mathbf e},\quad
 4\mathcal T M_1 ,
\]
the last three entries equal $2p,4p^2,4pM_1$. With respect to this list, $\widehat\Phi-(M_c-M_1)/2$ has coefficient vector $(1/4,1/4-B,b_0,b_1/2,b_2/4,-K/2)$, where
\begin{align*}
 b_0&=B^2(1-1/a-1/(2u))-KB-T_0lu,\\
 b_1&=T_0(l+u)+2KB-K^2/2+B^2(u+2a)/(2a^2u),\\
 b_2&=K^2-T_0-B^2/(2a^2u).
\end{align*}
For each row the data give $\lambda$, nonnegative vectors $\beta^+,\beta^-$ and vectors $v_s$ for rooted products $W_s$. Let $\mathrm{Id}$ denote the identity operator. The program checks that the following form has nonnegative coefficients.
\begin{align*}
 &\epsilon X_{\mathbf e}-\mu\nu+cZ-\gamma(u\,\mathrm{Id}-\mathcal T)X_{\mathbf e}
    -\xi(2.415P-R)-\widehat\Phi\\
 &\quad +\lambda^{\mathsf T}A-\sum_s v_s^{\mathsf T}W_s v_s
 -(\beta^+)^{\mathsf T}(u\,\mathrm{Id}-\mathcal T)X_{\le4}
 -(\beta^-)^{\mathsf T}(\mathcal T-l\,\mathrm{Id})X_{\le4}.
\end{align*}
Since $X_H\ge0$, the checked form evaluates to a nonnegative number. The extension forms vanish. The quadratic forms and the two interval terms subtracted on the second line are nonnegative for $l\le p\le u$. This proves \eqref{eq:cert} on the entire interval.

\subsection{Reproducing the verification}

Extract both files together and run
\begin{center}\texttt{python -I -B verify.py}\end{center}
using Python 3.10 or later. The program uses only the standard library. It reconstructs the patterns and checks the certificates in \texttt{data.json}.

The first pair in lexicographic order supplies the least significant ternary digit. The numbers of isomorphism classes of retained patterns of orders two through six are $1,5,48,696,24\,527$, respectively. One position per automorphism orbit gives $2\,965$ neighbor-extension forms.

Each data row starts with $(l,u,a,K,B,T_0,\mu,c,\epsilon,\gamma,\xi,\sigma)$. Divide the first six stored integers by $10^3$ and the next five by $10^9,10,10^{10},10^6,10^6$, respectively. The selector $\sigma\in\{0,1\}$ specifies unit weights for $\sigma=0$ and the weights for the last four intervals in Section~\ref{sec:stability} for $\sigma=1$. Next come the denominator $d$, the concatenated multipliers $(\lambda,\beta^+,\beta^-)$ and the square blocks. Each block specifies the number $r$ of roots, the number $j$ of added positions, the root code, a signed column map and integer rows. Divide the stored multipliers by $d^2$ and the stored row entries in the square blocks by $d$. A zero index inserts zero, and an index $\pm i$ selects entry $i$ with that sign, starting at one. Groups are ordered by their least flag code. Clearing denominators leaves only integer arithmetic. The five checks use $532$, $655$, $727$, $649$ and $640$ squares, respectively, with $25\,277$ coefficients in every check.

To obtain the first four certificates, we optimized the linear multipliers for a fixed set of squares. We evaluated each rooted product matrix at the dual solution and added squares corresponding to eigenvectors with negative eigenvalues. We then repeated the optimization. The search used floating-point arithmetic. Only the final integer identities are used in the proof.

The program also checks the numerical bounds in Sections~\ref{sec:exchange}--\ref{sec:integer} using integer and rational arithmetic. For logarithms it first reduces the argument by powers of two to $1\le y\le2$. Let $z=(y-1)/(y+1)$. Then
\[
 0\le \log y-2\sum_{j=0}^{15}\frac{z^{2j+1}}{2j+1}
 \le \frac{2z^{33}}{33(1-z^2)} .
\]
This follows by integrating the geometric series for $2/(1-z^2)$.
\end{document}